\documentclass{article}
\usepackage{arxiv}
\usepackage[utf8]{inputenc}
\usepackage[T1]{fontenc}
\usepackage{booktabs,microtype,graphicx}
\usepackage{amsmath,amssymb,amsfonts,amsthm,parskip}
\usepackage{caption}
\usepackage{authblk}
\usepackage{hyperref,url}
\newtheorem{theorem}{Theorem}
\newtheorem{lemma}{Lemma}
\newtheorem{proposition}{Proposition}

\title{Spectral approximation and constrained sampling of equilibria in Zeitlin's model}
\date{December, 2026}
\author[1,2]{James Chok\thanks{%
  \href{mailto:james.chok@ed.ac.uk}{james.chok@ed.ac.uk}}%
  \hspace{0.5em}}
\author[ ]{Domenic Petzinna}
\affil[1]{School of Mathematics and Maxwell Institute for
  Mathematical Sciences, University of Edinburgh, United Kingdom}
\affil[2]{School of Mathematics and Statistics, UNSW Sydney,
  Australia}
\renewcommand{\shorttitle}{Computing equilibria in Zeitlin's model}
\hypersetup{
pdftitle={Spectral approximation and constrained sampling of equilibria in Zeitlin's model},
pdfauthor={James Chok, Domenic Petzinna},pdfsubject={Numerical analysis and statistical computation},
pdfkeywords={Zeitlin model, spectral approximation, matrix entropy, constrained Hamiltonian Monte Carlo, microcanonical equilibrium, Harish-Chandra-Itzykson-Zuber integral, Miller-Robert-Sommeria theory},
hidelinks}
\begin{document}
\maketitle

\begin{abstract}
What does a typical large-scale flow on a sphere look like when its energy, angular momentum, and full set of vorticity levels are fixed? We study this question in Zeitlin's matrix model, where the vorticity becomes an $N\times N$ matrix with fixed eigenvalues. We test two predictions. One is the classical theory of Miller, Robert, and Sommeria (MRS). The other maximizes a matrix entropy, which measures how many model states share a given large-scale flow. We compute its maxima by Newton iteration in 440 spherical harmonics and compare both predictions with constrained Hamiltonian Monte Carlo samples. For all 32 random initial fields, and at every matrix size tested, matrix entropy more closely predicts the aligned, smoothed mean flow. For the 16 vortex fields at the largest size, $N=256$, its mean error is $2.3\%$, compared with $30\%$ for MRS. At this size, the chains for 14 of the 16 fields show signs of slow mixing, so we use them to identify competing flows rather than measure how often each occurs. In one field, they led us to three further entropy maxima, including the highest one found. We also prove that, for uniformly bounded spectra with a nondegenerate limit and energies inside the allowed range, the equilibrium concentrates exponentially around the maximizers of the limiting matrix entropy.
\end{abstract}

\keywords{Spectral approximation \and Matrix entropy \and Constrained Hamiltonian Monte Carlo \and Spherical flows}

\section{Introduction}

Two-dimensional flows on a sphere can organize themselves into a few large, long-lived vortices \cite{dritschel,modin}. Can we predict the final arrangement without following the motion? Statistical theories try to do so using only the conserved quantities. The classical theory of Miller, Robert, and Sommeria (MRS) fixes the energy, the angular momentum, and the area occupied by each vorticity level, then chooses the flow with the largest mixing entropy \cite{miller,robert}. However, its predictions do not always agree with simulation. Indeed, Ryono and Ishioka \cite{ryono} found discrepancies with time integration even when they retained the full distribution of levels.

A comparison with time integration mixes two questions. Does the theory describe the equilibrium correctly, and has the flow had time to reach it? Sampling the equilibrium directly isolates the first question. Potters, Vaillant, and Bouchet \cite{potters} did this for a lattice version of the Euler equations on a doubly periodic domain with two or three vorticity levels, and found agreement with MRS.

We ask the first question on the sphere, using Zeitlin's model \cite{zeitlin}. The model represents the vorticity by a traceless $N\times N$ matrix, which encodes $N^2-1$ real spherical harmonic coefficients, or $65\,535$ at $N=256$. The eigenvalues of the matrix play the role of the vorticity levels. The motion conserves them, together with the energy and angular momentum.

The matrix model has its own entropy, which differs from that of MRS. The Hermitian matrices with the prescribed eigenvalues form a single orbit, meaning that any one can be turned into any other by a unitary change of basis. A large-scale flow is likely if a large fraction of the orbit produces it. The total volume of the orbit is known \cite{iyer}, but it does not tell us this fraction. We derive the exponential rate of the fraction from a matrix integral and use the rate to define a limiting matrix entropy. Maximizing the matrix entropy gives a second prediction of the equilibrium flow, alongside that of MRS.

\begin{figure}[tbp]
\centering
\includegraphics[width=\linewidth]{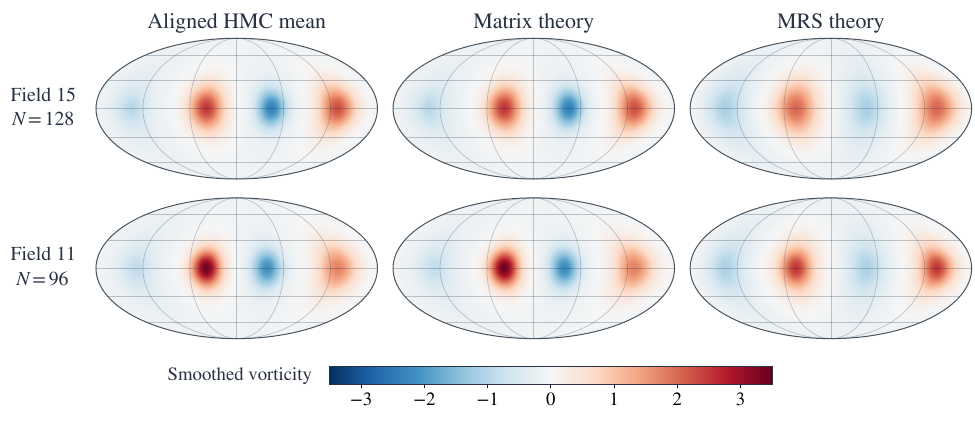}
\caption{Vorticity in two illustrative equilibria, with one color scale for all six maps. For the left column, we brought the quadrupole axes of each sample into a common frame before averaging. The other columns show entropy maxima. All maps retain degrees through 16 and use heat smoothing at time $1/64$. In field 15 the dark blue vortex near the center is much stronger than its partner on the left. In field 11 the two positive vortices also differ markedly. Appendix~\ref{app:align} gives the orientation convention, and Section~\ref{sec:observables} describes the separate quantitative test of spatial agreement.}
\label{fig:maps}
\end{figure}

To compute the matrix prediction at finite $N$, we search for entropy maxima using Newton iteration and derivatives of the matrix integral. The calculation keeps all $N$ eigenvalues but represents the flow with only 440 spherical harmonics (degrees 1 through 20). To test both theories, we sample the orbit at fixed energy and zero angular momentum by constrained Hamiltonian Monte Carlo (HMC).

Figure~\ref{fig:maps} compares the two fields. Rotational symmetry makes the mean vorticity vanish, so we align the samples before averaging them. In field 15 at $N=128$ the two negative vortices lie at opposite ends of an axis but have very different strengths, $-2.32$ and $-0.96$ in the smoothed mean. Matrix entropy predicts $-2.35$ and $-0.97$, whereas MRS predicts $-1.13$ at both ends. The difference between the ends is a useful test. The quadrupole, which is the degree-two part of the field, can locate all four vortices, but it takes equal values at opposite points. Only odd-degree harmonics can make the two ends differ.

We compare the theories on 16 random vortex fields up to $N=256$ and 16 smooth random fields up to $N=128$. Our main findings are as follows.

\begin{itemize}
\item Matrix entropy gives a closer prediction of the aligned flow for every field at every size tested. At $N=256$ the mean relative errors on 15 of the 16 vortex fields are $1.83\%$ for matrix entropy and $30.32\%$ for MRS. Including field 2, for which the matrix theory predicts two competing flows, gives $2.31\%$ and $30.08\%$.
\item Matrix entropy also gives a closer prediction of the kurtosis in 175 of the 176 field-size combinations. Kurtosis, or the normalized fourth moment, measures how strongly a few intense vortices dominate. A theory could get this one number right and still misplace the vortices, so we test their strengths and positions separately.
\item At the largest size many chains stay near one flow for a long time. Comparing chains then shows which competing flows occur.
\item Sampling can reveal entropy maxima that the search misses. In field 11 at $N=256$ the mean kurtosis of six chains was close to the prediction, while the remaining two gave much larger values. Starting the solver from the sampled flows revealed four distinct local maxima in all. The highest of the four was one of the new ones. We keep the original forecast in the comparisons and use the additional solutions to study how the ordering of the maxima changes with $N$.
\item Theorem~\ref{thm:concentration} proves that the exact equilibrium concentrates around the maximizers of the limiting matrix entropy, connecting the calculation to the equilibrium that the chains sample.
\end{itemize}

The paper first sets up the theory. Section~\ref{sec:problem} defines the equilibrium and Section~\ref{sec:theory} derives the two predictions. We then describe the entropy solver (Section~\ref{sec:solver}) and the sampler (Section~\ref{sec:sampling}). Section~\ref{sec:experiment} sets out the experiments and Section~\ref{sec:checks} checks the numerical accuracy of the predictions. The results follow in two parts. Section~\ref{sec:results} compares the predictions with the samples, and Section~\ref{sec:two} examines competing states and the reliability of their sampled frequencies.

\section{The discrete equilibrium problem}
\label{sec:problem}

Zeitlin's model replaces a vorticity field on the sphere by an $N\times N$ Hermitian matrix. The matrix eigenvalues play the role of the vorticity levels, and the flow never changes them. To predict the equilibrium we need two things. The first is a way to pass between matrices and spherical harmonics, so that we can compare a sampled matrix with a computed flow (Section~\ref{sec:harmonics}). The second is the equilibrium measure itself: the natural uniform measure on matrices with the given eigenvalues, conditioned on the energy and on zero angular momentum (Section~\ref{sec:orbit}).

\subsection{Matrix resolution and spherical harmonics}
\label{sec:harmonics}

We begin with the conventions on the sphere. Normalize the area measure $dx$ to one and write $\langle f\rangle=\int f\,dx$ and $(f,g)=\langle fg\rangle$. Let $L^2_0$ be the real mean-zero fields, $\mathcal H_\ell$ the harmonics of degree $\ell$, and $P_\ell$ their orthogonal projection. Let $K=(-\Delta)^{-1}$ on $L^2_0$, extended by zero on constants, so that a vorticity field $w$ has stream function $Kw$. The kinetic energy and angular momentum are
\begin{equation}
 H(w)=\tfrac12(w,Kw),\qquad L(w)=\langle xw\rangle,\qquad
 KP_\ell=\frac{P_\ell}{\ell(\ell+1)}\quad(\ell\ge1).
 \label{eq:energy}
\end{equation}
Zero angular momentum removes degree one. The largest available scale is then the quadrupole (degree two).

The matrix model \cite{zeitlin,modin} has matching objects. Let $X_i$ be the Hermitian spin-$(N-1)/2$ generators, with $[X_1,X_2]=iX_3$ and cyclically. Set $\hbar_N=2/\sqrt{N^2-1}$ and let $\widehat x_i=\hbar_N X_i$ stand for the coordinates $x_i$. The normalized trace $\tau_N=N^{-1}\operatorname{Tr}$ replaces the average over the sphere, with norm $\|A\|_2^2=\tau_N(A^*A)$. The Laplacian and its inverse become
\[
 -\Delta_N A=\sum_{i=1}^3[X_i,[X_i,A]],\qquad
 K_N=(-\Delta_N)^{-1}\ \text{on traceless matrices},\qquad K_N I=0.
\]
The matrices contain one copy of each $\mathcal H_\ell$ for $0\le\ell<N$.

A map $T_N$ carries fields to matrices. It sends a spherical harmonic to the corresponding symmetrized homogeneous harmonic polynomial in the $\widehat x_i$, with a positive normalization factor that makes it an isometry for the normalized trace inner product. Thus $T_N1=I$, $T_Nx_i=\widehat x_i$, and $K_NT_N=T_NK$. We drop degrees $\ell\ge N$ when applying $T_N$ to a general field.

For $1\le p<N$ write $V_p=\bigoplus_{\ell=1}^p\mathcal H_\ell$ and $P_{\le p}=\sum_{\ell=1}^p P_\ell$. The traceless Hermitian matrices represent $V_{N-1}$ exactly. If $Y_{\ell j}$ is a real orthonormal harmonic, its coefficient in the field represented by $W$ is $\tau_N(WT_N(Y_{\ell j}))$. Through these coefficients we can compare a sampled matrix with a flow computed in a smaller space $V_p$.

\subsection{Conditional measure on the orbit}
\label{sec:orbit}

We now define the equilibrium. Fix the eigenvalues in a real traceless diagonal matrix $\Lambda_N$ and draw $U$ from the Haar measure, the uniform distribution on the unitary group $U(N)$. This gives a random matrix, the field it represents, and the values of the four constraints,
\begin{equation}
 W=U\Lambda_NU^*,\qquad w_N=T_N^{-1}W,\qquad
 F_N(U)=\left(\tfrac12\tau_N(WK_NW),(\tau_N(\widehat x_i W))_{i=1}^3\right).
 \label{eq:orbit}
\end{equation}
In particular $F_N(U)=F_\infty(w_N)$ for $F_\infty=(H,L)$. The flow $\dot W=i[W,K_NW]/\hbar_N$ is Hamiltonian on the orbit and preserves these four quantities. By unitary invariance, the symplectic volume that the flow also preserves is proportional to the pushforward of Haar measure. The microcanonical equilibrium at energy $E_N$ and zero momentum is therefore the normalized pushforward under $U\mapsto w_N$ of
\begin{equation}
 \delta\big(F_N(U)-(E_N,0)\big)\,dU .
 \label{eq:micro}
\end{equation}
We denote the resulting probability by $\pi_N$ and interpret conditioning as a limit of shrinking balls in the four constraint coordinates.

In the numerical problem, the inputs are the eigenvalues of $\Lambda_N$ and the energy $E_N$. We seek the most likely large-scale flows under $\pi_N$, up to orientation. The solver and the sampler approach this problem differently. The solver uses the full spectrum but keeps only $p(p+2)$ real coefficients of the flow. The Markov chain evolves the full matrix, from which we calculate each observable at its own resolution. Two parameters therefore control the resolution, and they do different things. Increasing $N$ changes the probability law. Increasing $p$ at fixed $N$ refines the approximation to a single variational problem.

\section{From the orbit measure to a variational prediction}
\label{sec:theory}

How likely is a given large-scale flow? Each theory answers with an entropy, and its prediction is the flow that maximizes this entropy under the constraints. Both use the eigenvalues $\lambda_{j,N}$ of the initial vorticity matrix with weights $1/N$. Denote their law by $\nu_N$ and its limit by $\nu$. At energy $E$, both maximize over
\[
 \mathcal C_E=\{w\in L^2_0:H(w)=E,\ P_1w=0\}.
\]
The theories differ in the probability they assign to a large-scale vorticity field $w$ before imposing the four constraints. We first define the matrix entropy and state the theorem that links it to equilibrium. We then define the MRS entropy and show where the two predictions separate.

\subsection{Matrix entropy}

To measure the probability of a flow, we use a test field $h$ to select the harmonic coefficients whose joint fluctuations matter. Weighting the orbit by an exponential of $(h,w_N)$ gives the Harish-Chandra--Itzykson--Zuber (HCIZ) pressure \cite{hc,iz},
\begin{equation}
 G_N(h)=\frac1{N^2}\log\int_{U(N)}
 \exp\{N\operatorname{Tr}(T_N(h)U\Lambda_NU^*)\}\,dU .
 \label{eq:pressure}
\end{equation}
The exponent equals $N^2(h,w_N)$. For uniformly bounded spectra converging in distribution, the limit $G_{\rm mat}(h)=\mathcal G(\mu_h,\nu)$ depends on $h$ only through its distribution $\mu_h=h_\#dx$ \cite{gz,gzadd,bgh}. The limiting entropy per $N^2$ is minus the convex conjugate of this pressure,
\begin{equation}
 S_{\rm mat}(w)=-I_{\rm mat}(w),\qquad
 I_{\rm mat}(w)=\sup_{h\in L^2_0}\{(h,w)-G_{\rm mat}(h)\}.
 \label{eq:rate}
\end{equation}
The rate $I_{\rm mat}$ measures how rare a large-scale flow is. Fix the values of finitely many harmonic coefficients and ask how likely a random matrix on the orbit is to come within a small tolerance of them. As $N$ grows, this probability decays like $\exp(-N^2I)$. When we then shrink the tolerance to zero, $I$ becomes the smallest value of $I_{\rm mat}$ among all flows with those coefficients. Appendix~\ref{app:concentration} derives the probability bounds behind this interpretation, including the lower bound required to justify the entropy.

\subsection{Concentration at fixed energy}
\label{sec:theorem}

The entropy describes random matrices on the whole orbit. The equilibrium is conditioned on an exact energy and zero angular momentum, and we need to know that the entropy still governs it. We first specify which energies are possible. Let $Q_\alpha$ denote the increasing quantile of a probability law $\alpha$. The largest pairing of $h$ with the vorticity levels is obtained by sorting them in the same order. Define
\begin{align*}
 B_\nu(h)&=\int_0^1 Q_{\mu_h}(t)Q_\nu(t)\,dt,\qquad
 \mathcal D_\nu=\{w\in L^2_0:(h,w)\le B_\nu(h)\ \text{for all }h\in L^2_0\},\\
 E_*&=\max\{H(w):w\in\mathcal D_\nu,\ P_1w=0\}.
\end{align*}
The set $\mathcal D_\nu$ includes all rearrangements of the prescribed levels and their mixtures, and $E_*$ is the largest energy they allow at zero angular momentum. Write $\mathcal M_{\rm mat}(E)$ for the maximizers of $S_{\rm mat}$ on $\mathcal C_E$.

\begin{theorem}[Concentration of the exact equilibrium]\label{thm:concentration}
Let $\Lambda_N$ be real diagonal and traceless with $\|\Lambda_N\|_{\rm op}\le M$ independently of $N$. Suppose $\nu_N$ converges weakly to a nondegenerate law $\nu$, and $E_N\to E$ with $0<E<E_*$. Then $\mathcal M_{\rm mat}(E)$ is nonempty and compact in weak $L^2$, and \eqref{eq:micro} defines a probability after normalization for all sufficiently large $N$. For every weakly open $L^2$ neighborhood $\mathcal U$ of $\mathcal M_{\rm mat}(E)$ there is a $c>0$ such that
\begin{equation}
 \pi_N\{w_N\notin\mathcal U\}\le e^{-cN^2}
 \qquad\text{for all sufficiently large }N .
 \label{eq:concentration}
\end{equation}
\end{theorem}

In words, a large matrix drawn from the equilibrium almost certainly shows a flow close to one of the entropy maximizers. Appendix~\ref{app:concentration} proves the theorem for conditioning at the specified energy.

Two features of the statement matter for the numerical work. First, closeness is measured in the weak topology. This controls every fixed set of harmonic coefficients. It also controls the entire vorticity field after heat smoothing for any fixed positive time, since the heat operator uniformly suppresses the high degrees on a bounded ball. We therefore compare smoothed fields. Second, the theorem allows several maximizers. If a single rotation orbit maximizes entropy, every continuous rotation-invariant statistic of the smoothed field converges in probability to its value on that orbit.

\subsection{Spatial mixing as a comparison}

MRS theory describes mixing point by point. The conditional probability of vorticity level $\lambda$ at $x$ has density $p(x,\lambda)$ relative to the level law $\nu$ \cite{miller,robert}. Three conditions hold. The probabilities at each point sum to one, each level keeps the area it occupies, and the mean of the levels gives the vorticity,
\[
 \int p(x,\lambda)\,d\nu(\lambda)=1,\qquad
 \int p(x,\lambda)\,dx=1,\qquad
 w(x)=\int\lambda p(x,\lambda)\,d\nu(\lambda).
\]
Among all such densities we maximize $-\iint p\log p\,dx\,d\nu$ to define $S_{\rm MRS}(w)$. For a test field $h$, the pressure $G_{\rm MRS}(h)$ is the supremum of $(h,w)+S_{\rm MRS}(w)$ over $w$. Maximizing first over the local probabilities gives
\begin{equation}
 p_h(x,\lambda)=\frac{\exp\{\alpha(\lambda)+\lambda h(x)\}}
 {\int\exp\{\alpha(s)+s h(x)\}\,d\nu(s)} .
 \label{eq:mrs}
\end{equation}
The multiplier $\alpha$ enforces the second condition. We solve for one multiplier per eigenvalue in the discrete problem, so that each level has its full prescribed area.

\subsection{Why the two predictions can differ}
\label{sec:differ}

A weak test field shows where the theories separate. Write $m_j=\int\lambda^j\,d\nu(\lambda)$, $v=m_2$, and $s_j=\langle h^j\rangle$. For centered levels and a small centered test field, the two limiting pressures have the expansions
\begin{align}
 G_{\rm mat}(h)&=\tfrac12 v s_2+\tfrac13 m_3s_3+O(\|h\|_\infty^4),\\
 G_{\rm MRS}(h)&=\tfrac12 v s_2+\tfrac16 m_3s_3+O(\|h\|_\infty^4).
\end{align}
To first order, the two theories agree, since both predict the response $vh$. They separate at the next order. When $m_3\ne0$, the matrix response to $h^2-\langle h^2\rangle$ is twice as large. The third free and classical cumulants both equal $m_3$, so they do not explain the factor of two. It arises because two matching three-cycles contribute to the leading unitary moment. Appendix~\ref{app:expansion} gives the calculation through fourth order, which also distinguishes the pressures for symmetric level laws.

To find the size of the difference at finite energy, we compute both predictions.

\section{A spectral solver for the constrained entropy problem}
\label{sec:solver}

Theorem~\ref{thm:concentration} concerns the exact law and the full limiting entropy. A computation needs two approximations. We replace the limiting pressure by the finite matrix pressure at the given $N$, and we restrict the test fields to $V_p$. Comparing the predictions with samples at the same $N$ tests the first approximation. For the second, we bound the truncation effect on the optimal value in Section~\ref{sec:bound} and check in Section~\ref{sec:refinement} how the computed flows change with $p$.

The rest of the section builds the solver. We write down the equations to be solved, bound the truncation effect, evaluate the pressure and its derivatives, and then find and test stationary points.

\subsection{Projected equations}

Let $G$ be either $G_N$ or the MRS pressure for $\nu_N$. On $V_p$ define the cost and entropy by
\[
 J_p(u)=\sup_{h\in V_p}\{(h,u)-G(h)\},\qquad S_p(u)=-J_p(u).
\]
The pressure gradient yields a flow. In the matrix calculation, $\nabla G_N(h)$ is the expectation of $w_N$ under the exponential weight in \eqref{eq:pressure}. We write $\nabla_p G$ for the gradient of the restriction, equivalently the projection of the full gradient onto $V_p$. At a differentiable constrained optimum with a finite dual solution, the stationary equations are
\begin{equation}
 w=\nabla_p G(h),\qquad h=bKw+d\cdot x,\qquad H(w)=E,\qquad L(w)=0 .
 \label{eq:stationary}
\end{equation}
Here $E$ denotes the target energy for that calculation. The scalar $b$ and vector $d$ enforce energy and angular momentum. We keep degree one in the test field so that the last three constraints can be imposed even though $P_1w=0$.

At a solution we compare values of $G(h)-(h,w)$ within each theory. At finite $N$ this value generally differs from the exact log probability.

\subsection{A bound on the effect of truncation}
\label{sec:bound}

How much can the omitted harmonics matter? For the matrix pressure we can compare the full and reduced minimum costs without assuming that the maximizing flow is unique. Fix $N$, put $J=J_{N-1}$ and $v_N=\tau_N(\Lambda_N^2)$. Let $m_p(E)$ and $m(E)$ be the minima of $J_p$ on $V_p\cap\mathcal C_E$ and of $J$ on $V_{N-1}\cap\mathcal C_E$, respectively, with value $+\infty$ when there is no finite-cost feasible field. The next result bounds the full minimum by two reduced ones, at the target energy and at a slightly lower energy.

\begin{proposition}[Bounds from two reduced problems]\label{prop:cutoff}
For $2\le p<N$, put $\rho_p=(p+1)(p+2)$. For $0\le E\le v_N/12$ define
\[
 E_-=\max\left\{0,\frac{2\rho_pE-v_N}{2\rho_p-12}\right\}.
\]
Then
\begin{equation}
 m_p(E_-)\le m(E)\le m_p(E).
 \label{eq:bracket}
\end{equation}
\end{proposition}

\begin{proof}
Write $P=P_{\le p}$. Every field on the orbit has squared norm $v_N$, so $G_N(h)\le\sqrt{v_N}\|h\|_2$. Scaling $h$ in the direction of $w$ shows that $J(w)<\infty$ implies $\|w\|_2^2\le v_N$. The costs are nonnegative and vanish at zero since the orbit has mean zero. By convexity, scaling a field toward zero cannot increase its cost.

The reduced cost satisfies
\[
 J_p(u)=\min_{Pw=u}J(w).
\]
Indeed, the infimum on the right is attained whenever finite, since $J$ has compact sublevel sets. Their projections are compact, so this infimum defines a lower semicontinuous convex function. Its conjugate is $G_N$ restricted to $V_p$ by finite-dimensional convex duality. Taking the conjugate once more gives the identity.

For any full feasible field $w$ of finite cost, write $e=H(Pw)$. Since the degree-one term vanishes, $\|Pw\|_2^2\ge12e$. Orthogonality and the first omitted eigenvalue of $-\Delta$ give
\[
 0\le E-e\le\frac{v_N-\|Pw\|_2^2}{2\rho_p}
 \le\frac{v_N-12e}{2\rho_p}.
\]
Thus $e\ge E_-$. Projecting $w$ and scaling the projection down to energy $E_-$ preserves zero momentum and cannot increase the cost. This proves the first inequality. Conversely, a reduced feasible field of finite cost has a full extension of equal cost. The extension retains zero momentum and has energy at least $E$. Scaling it down to $E$ proves the second inequality. At zero energy the zero field suffices.
\end{proof}

The energy interval in \eqref{eq:bracket} has width at most $v_N/(2\rho_p)$. For field 15, $v_N=1$ and $E=0.02767449$ to eight decimal places. The width falls from $0.0007324$ at $p=20$ to $0.0002992$ at $p=32$.

These widths are energy differences. To turn them into a bound on the cost, we need the reduced optimal values at both energies. We check the computed flows directly in Section~\ref{sec:refinement}.

\subsection{Evaluating the pressure and its derivatives}
\label{sec:pressure}

The matrix calculation uses the determinant formula \cite{hc,iz}. For ordered test eigenvalues $a_i$ and levels $\lambda_i$, the integral in \eqref{eq:pressure} is
\[
 \frac{\prod_{j=1}^{N-1}j!}{N^{N(N-1)/2}}\,
 \frac{\det[\exp(Na_i\lambda_j)]_{i,j=1}^N}
 {\prod_{i<j}(a_j-a_i)(\lambda_j-\lambda_i)} .
\]
The difficulty is cancellation. Both Vandermonde products and the determinant can be tiny when eigenvalues are close, although their ratio has a continuous extension at ties.

To obtain derivatives, write $y_i=Na_i$, $D_{ij}=\exp(y_i\lambda_j)$, $B=D\operatorname{diag}(\lambda)D^{-1}$, and $g_i=\partial_{y_i}(N^2G_N)$. Differentiating the log determinant and the Vandermonde factor gives
\[
 g_i=B_{ii}-\sum_{j\ne i}\frac{1}{y_i-y_j},\qquad
 \partial_{y_j}g_i=-B_{ij}B_{ji}-\frac{1}{(y_i-y_j)^2}\quad(i\ne j).
\]
The diagonal derivative is $(B^2)_{ii}-B_{ii}^2+\sum_{j\ne i}(y_i-y_j)^{-2}$. If $V$ diagonalizes $T_N(h)$, the derivative in a direction $f$ is $N^{-1}\sum_i g_i(V^*T_N(f)V)_{ii}$. Differentiating the eigenvectors adds off-diagonal terms to the Hessian with divided differences $(g_i-g_j)/(a_i-a_j)$. For gaps below $10^{-6}$ we use the symmetric approximation $N[(\partial_{y_i}g_i+\partial_{y_j}g_j)/2-\partial_{y_j}g_i]$.

For the original forecasts, we control the cancellation with ball arithmetic. We increase the precision of the determinant calculation until the radii of the log ratio and the requested derivatives are at most $10^{-13}$ at the supplied eigenvalues. The diagonalization and the change of basis use double precision. If the smallest adjacent test gap falls below $10^{-13}$, the implementation adds $10^{-12}j$ to ordered eigenvalue $a_j$, numbering from zero. Appendix~\ref{app:eleven} describes the scaled evaluation used in the subsequent field 11 searches.

For MRS we integrate on 64 Gauss--Legendre nodes in $x_3$ and 128 equally spaced longitudes. At each evaluation we solve for the multipliers in \eqref{eq:mrs} by damped Newton iteration, targeting a maximum relative error of $10^{-12}$ in the level weights $1/N$. We eliminate their variations from the Hessian by a Schur complement. The code uses a sum over levels in the partition function, so the computed pressure includes the additive constant $\log N$ relative to the probability normalization. This cancels from all derivatives and within-theory entropy differences.

\subsection{Finding and testing stationary points}
\label{sec:newton}

Each search has three stages. An entropy iteration brings a starting field near a solution, a Newton iteration refines it, and a curvature test decides whether the result is a local maximum.

\paragraph{Entropy iteration.} We use an iteration of the type used by Turkington and Whitaker \cite{turkington}. Given a field $z$, replace $H(w)=E$ by its linearization $(Kz,w)=E+H(z)$. The resulting dual problem has only four variables. We minimize
\[
 G(bKz+d\cdot x)-b\{E+H(z)\}
\]
over $b$ and $d$, then use the pressure gradient as the next field. When the linear constraint is solved exactly, $H(w)=E+H(w-z)$. The energy therefore stays too high until the iteration has converged, and we return to the nonlinear constraint when refining a candidate.

\paragraph{Newton refinement.} We eliminate $w$ by setting $w=\nabla_pG(h)$ and write $P_{2:p}=P_{\le p}-P_1$. The residual in harmonic coordinates is
\[
 R(h,b)=\left(P_1w,\ P_{2:p}(h-bKw),\ \frac{H(w)-E}{E}\right).
\]
The degree-one part of $h$ supplies the free momentum multipliers. We solve the linearized system in least squares, discarding singular values below $10^{-6}$ times the largest, and backtrack until the residual decreases. We stop at $\|R\|_\infty<10^{-8}$. Least squares is needed because rotating a solution gives another solution, so a singular Jacobian can occur even at an isolated shape.

\paragraph{Curvature test.} Put $C=\nabla_p^2G(h)$. When $C$ is invertible, differentiating the dual relation gives the constrained second variation
\begin{equation}
 Q=Z^\mathsf T(-C^{-1}+bK)Z,\qquad
 \operatorname{range}Z=\{u\in V_p:P_1u=0,\ (Kw,u)=0\},
 \label{eq:curvature}
\end{equation}
where $Z$ has orthonormal columns. The searches count eigenvalues of $Q$ larger than $10^{-6}$ times the magnitude of its most negative eigenvalue as ascending directions. When we find such a direction, we perturb the field along the leading eigenvector, restore its energy, and restart. Otherwise we retain the candidate as a numerical local maximum. When a search finds more than one maximum, we choose between them as described in Section~\ref{sec:fields}.

\subsection{Cost of one search}

Let $k=p(p+2)$. A dense implementation diagonalizes an $N\times N$ Hermitian matrix and evaluates an $N\times N$ determinant and inverse at each Newton step. Each operation takes $\mathcal{O}(N^3)$ arithmetic operations with conventional dense linear algebra. The cost per operation in the determinant calculation depends on the precision. Transforming $k$ dense basis matrices into the eigenbasis costs $O(kN^3)$, forming their Hessian contributions costs $O(k^2N^2)$, and the dense Newton solve costs $O(k^3)$. The dense basis and Hessian require $O(kN^2+k^2)$ stored numbers. In the cutoff study, we store only the nonzero diagonal pair of each basis matrix and form the Hessian in blocks. At fixed $k=440$ the matrix operations and the precision needed for the determinant can still dominate the cost.

\section{Constrained Hamiltonian Monte Carlo}
\label{sec:sampling}

The entropy solver predicts which large-scale flow is most likely. To test that prediction, we need typical states of the equilibrium, obtained without using the solver. We generate them with a Markov chain that moves among matrices with the prescribed eigenvalues while holding the energy and angular momentum fixed. Section~\ref{sec:target} derives the density the chain must target, including a determinant factor that comes from the constraints. Section~\ref{sec:proposal} describes the proposal and its acceptance test. Section~\ref{sec:validation} checks the method at $N=4$, where independent draws provide a reference.

\subsection{Sampling the conditional measure}
\label{sec:target}

The chain must target the conditional measure \eqref{eq:micro}, which is not uniform on the constraint surface. To find its density, use the frame $U\mapsto e^{itD}U$ with metric $\operatorname{Tr}(D^2)$ on Hermitian generators, and write $g_a$ for the gradient of constraint $a$. Differentiating \eqref{eq:orbit} gives
\[
 g_0=\frac{i}{N}[W,K_NW],\qquad
 g_j=\frac{i}{N}[W,\widehat x_j]\quad(1\le j\le3),\qquad
 \Gamma_{ab}=\operatorname{Tr}(g_a g_b).
\]
We call $\Gamma$ the Gram matrix of the constraint gradients. On the regular surface, the coarea formula gives a density proportional to $(\det\Gamma)^{-1/2}$ relative to surface area. The factor has a simple origin. A thin window in the four constraint values contains more volume where the constraints vary slowly in the normal directions. The normalized trace metric in Appendix~\ref{app:concentration} changes only by a constant.

\subsection{An isospectral proposal and its acceptance test}
\label{sec:proposal}

The proposal follows a short Hamiltonian trajectory that stays on the constraint surface, using a RATTLE update \cite{rattle,lelievre}. We draw a Gaussian momentum $\xi$ with kinetic energy $\operatorname{Tr}(\xi^2)/2$ and project it onto the tangent space by subtracting $\sum_{a,b}g_a(\Gamma^{-1})_{ab}\operatorname{Tr}(g_b \xi)$.

\paragraph{One step.} Each step uses the Cayley transform
\begin{equation}
 \zeta=\xi-\sum_{a=0}^3\eta_a g_a,\qquad
 R_\epsilon=(I-i\epsilon \zeta/2)^{-1}(I+i\epsilon \zeta/2),\qquad
 W'=R_\epsilon W R_\epsilon^* .
 \label{eq:step}
\end{equation}
Conjugation preserves all eigenvalues in exact arithmetic. The multipliers $\eta_a$ must be chosen so that $W'$ satisfies the four constraints. We solve for them by Broyden iteration, requiring a maximum absolute residual below $10^{-13}$ within 60 evaluations. We then project $\zeta$ onto the new tangent space.

A good starting guess keeps the solve short. At the first step we start with $\eta=0$ and inverse Jacobian $-\Gamma^{-1}/\epsilon$. We carry the updated inverse Jacobian to the next step and predict its multiplier by $2\mu-\eta$, where $\mu$ contains the coefficients removed by the final tangent projection. The inverse update measures multiplier increments in the current Gram metric $\Gamma$.

\paragraph{Acceptance.} For a completed trajectory the Metropolis test accepts with probability $\min\{1,\exp(-\Delta\mathcal E)\}$, where $\Delta\mathcal E$ is the final minus initial value of
\[
 \mathcal E(W,\xi)=\tfrac12\operatorname{Tr}(\xi^2)+\tfrac12\log\det\Gamma .
\]
The second term accounts for the density $(\det\Gamma)^{-1/2}$.

\paragraph{Reversibility.} The test is valid only if the trajectory can be retraced. We negate the final momentum and run the trajectory backward with a fresh multiplier predictor. At each reversed step, we compare the matrix and momentum with their stored forward values, reversing the momentum sign. An error of at least $10^{-8}$ in any real or imaginary component, or a failed solve in either direction, rejects the proposal. During adaptation we retrace every completed trajectory. Once the step size is fixed, we skip this work if the Metropolis test has already rejected the proposal.

\paragraph{Volume preservation.} On a smooth reversible branch the update preserves constrained phase volume in exact arithmetic, so no further Jacobian enters the test. The Cayley drift in \eqref{eq:step} is the unit-time Hamiltonian flow of $\operatorname{Tr} f_\epsilon(\zeta)$ with $f_\epsilon'(s)=2\arctan(\epsilon s/2)$. Its generator commutes with $\zeta$, so the right-trivialized momentum stays fixed. Both momentum corrections are normal to their constraint surfaces and leave the canonical one-form unchanged on tangent variations. Pulling back the symplectic form through the three maps gives the result.

\subsection{Validation against independent Haar draws}
\label{sec:validation}

Does the chain sample the right distribution, including the determinant factor? At $N=4$ we can check, because independent Haar draws close to the constraint surface are affordable. With eigenvalues $(-1.3,-0.4,0.2,1.5)$, we retained 343,171 of 40 million draws near $E=0.085578$ for the energy-only test and 161,092 of 160 million near $E=0.060153$ with $|L|<0.05$ for the joint test. The energy half-widths were $0.01$ and $0.05$ times the energy standard deviation in a pilot Haar sample. In the joint test, we extrapolated each reference moment linearly to zero in $|L|^2$.

\begin{table}[htbp]
\centering
\caption{Check at $N=4$. The two HMC runs in each row differ only in whether they include the Gram determinant in the acceptance test. Parentheses give the signed difference from the reference in estimated standard errors.}
\label{tab:control}
\small
\begin{tabular}{llrrr}
\toprule
Constraints & Observable & Haar shell & HMC & HMC without Gram factor\\
\midrule
Energy & Degree-two share & 0.3703 & 0.3704 \,($0.0$) & 0.3460 \,($-60.5$)\\
Energy and momentum & Kurtosis & 2.4790 & 2.4765 \,($-1.4$) & 2.4620 \,($-9.3$)\\
\bottomrule
\end{tabular}
\end{table}

The Gram determinant matters (Table~\ref{tab:control}). Without it, HMC missed the reference by $60.5$ estimated standard errors in the energy-only test and by $9.3$ in the joint test. With it, the discrepancies fell to $0.0$ and $1.4$. For the joint test we used the kurtosis of $\langle x|W|x\rangle$, where $|x\rangle$ is the spin coherent state pointing along $x$. The degree-two share would not have been informative there, because at zero momentum only degrees two and three remain and the energy and enstrophy then fix it.

Each proposal used four steps of size $0.2$. For this check we initialized the multiplier at zero and verified the return of $W$ after each step. We discarded 200 of 400,000 moves per run and combined variance estimates from 100 blocks with the uncertainty in the shell mean. With the Gram factor, failed solves or reversal checks led to 72,518 rejections in the energy-only run and 13,239 in the joint run.

This experiment checks the sampling weights in a small system. At larger sizes we assess how well the chains explore by comparing starts and, when two states compete, counting transitions.

\section{Numerical experiments}
\label{sec:experiment}

The experiments follow the same initial fields across matrix sizes. For each field and size, we compute both predictions, sample the equilibrium with eight chains, and measure how far each prediction is from the samples. This section describes the fields and forecasts, the sampling protocol, and the error measures.

Three resolutions appear below. The matrix size $N$ varies while each initial spherical field stays fixed. For the forecasts, the entropy solver uses the highest degree $ p=20$, and we vary it separately to check the numerical solutions and their relative entropies. The highest degree saved from the chains for spatial comparisons is $q=16$.

\subsection{Matched fields and forecasts}
\label{sec:fields}

\paragraph{Initial fields.} We generated 16 independent vortex fields, each from 30 uniformly distributed centers $u_j$ on the sphere and independent standard normal strengths $g_j$. We removed the mean and angular momentum, truncated at degree 20, and normalized to unit root mean square,
\begin{equation}
 f=\sum_{\ell=2}^{20}P_\ell\sum_{j=1}^{30}g_j\exp(-20|x-u_j|^2),
 \qquad w_0=f/\|f\|_2 .
 \label{eq:vortices}
\end{equation}
At each resolution, we used the spectrum of $T_N(w_0)$ and energy $H(w_0)$. Across resolutions, the initial spherical field and its energy are fixed, but its finite spectrum changes. The energies ranged from $0.01752$ to $0.03057$. The limiting law is the distribution of $w_0$ by Lemma~\ref{lem:grid}. Appendix~\ref{app:interior} verifies the interior-energy hypothesis of Theorem~\ref{thm:concentration} almost surely for this family. Section~\ref{sec:smooth} describes a second family of 16 smooth fields.

Comparisons at different sizes use the same initial fields and are therefore dependent.

\paragraph{Forecasts.} The forecasts come from the entropy calculations alone, with no parameter fitted to the samples. At $N=96$ we used four starts per theory and field, increased to eight for field 15. We initialized the searches with degree-two patterns and varied the degree-three component to allow unequal vortices at opposite points. At $N=256$, the original searches continued from smaller sizes. Multiple starts can reveal competing solutions but cannot certify a global maximum. For the vortex fields at $N=128$ and $256$ we give the kurtosis forecasts to three decimal places.

\paragraph{Fields with several maxima.} Where two maxima competed, we selected the one with the larger approximate weight from Section~\ref{sec:weights}. This selects the higher-kurtosis state for field 2 at $N=256$. Because the matrix calculation predicts two competing flows for this field, we report averages at $N=256$ both with and without it, using the selected forecast when it is included. We also score the chains against each of the two flows separately. For field 11 at this size the original search gave a single forecast of $9.813$. Additional maxima found using the chains enter only the exploratory analysis in Section~\ref{sec:eleven}.

\subsection{Sampling protocol and uncertainty}

For each field and size in Table~\ref{tab:settings} we ran eight independently initialized chains. To start a chain, we ordered the eigenvalues along a randomly perturbed quadrupole, applied a random unitary rotation adjusted to the target energy, and projected onto all four constraints. Four chains started from prolate quadrupoles and four from oblate ones. The random seeds differed across chains.

Each proposal used ten constrained steps. We initialized the step size at $0.1/N$ and multiplied the nominal step size by a single independent uniform draw from $[0.8,1.2]$ for each trajectory. During the first 4,000 moves, we adapted the nominal step size by dual averaging \cite{hoffman} targeting $80\%$ acceptance. We froze it, discarded another 1,000 moves, and retained the next 10,000, including repeated states after rejections. This gives 80,000 draws per field and size.

\begin{table}[htbp]
\centering
\caption{Sampling runs. Each case is one initial field at one matrix size. The same 16 fields within each family recur at every listed size.}
\label{tab:settings}
\small
\begin{tabular}{llrrr}
\toprule
Family & Matrix sizes $N$ & Cases & Chains & Retained draws\\
\midrule
Smooth & 32, 48, 64, 96, 128 & 80 & 640 & 6,400,000\\
Vortex & 32, 48, 64, 96, 128, 256 & 96 & 768 & 7,680,000\\
\midrule
Total & & 176 & 1,408 & 14,080,000\\
\bottomrule
\end{tabular}
\end{table}

Acceptance averaged $80.97\%$ over the retained runs and ranged from $78.36\%$ to $83.72\%$. No retained proposal recorded a failed solve or reversal check. The largest recorded constraint residual was $1.00\times10^{-13}$. These checks concern the integrator. To test whether the chains agree with one another, we used rank-normalized split $\widehat R$, including the folded diagnostic, and effective sample sizes (ESS) for the bulk and the two tails \cite{vehtari}. We flagged a statistic if $\widehat R\ge1.01$, or either the bulk ESS or the smaller ESS at the $5\%$ and $95\%$ quantiles fell below 400. Each diagnostic uses all eight chains. We retained all cases in the comparisons, including those with warnings.

\begin{table}[htbp]
\centering
\caption{Number of vortex fields out of 16 with a mixing warning. The groups of statistics are nested. None of the 80 smooth cases gave a warning on any of the twelve statistics.}
\label{tab:chains}
\small
\begin{tabular}{lrrrrrr}
\toprule
Statistic & $N=32$ & 48 & 64 & 96 & 128 & 256\\
\midrule
Smoothed kurtosis & 0 & 0 & 0 & 1 & 1 & 11\\
Any of five flow statistics & 0 & 0 & 0 & 2 & 4 & 14\\
Any of twelve statistics & 0 & 0 & 2 & 6 & 13 & 15\\
\bottomrule
\end{tabular}
\end{table}

We applied the check to five flow statistics. They are the smoothed kurtosis $\kappa_{1/64}$, the degree-two energy fraction, the quadrupole shape $\sqrt6\operatorname{Tr}(A^3)/(\operatorname{Tr}A^2)^{3/2}$ for $P_2u=x^\mathsf T A x$, and the two absolute differences in smoothed vorticity at opposite ends of the extreme principal axes. We call these differences the positive-vortex and negative-vortex gaps. Appendix~\ref{app:series} gives the seven further statistics that complete the group of twelve.

Mixing deteriorates as $N$ grows, and at $N=256$ only fields 7 and 16 passed all five checks (Table~\ref{tab:chains}). We therefore report errors against the sampled averages and examine the individual chains where their disagreement matters most.

We average the chains within each field, compute errors field by field, and give each field equal weight. A paired standard error across fields is the sample standard deviation of the paired differences divided by the square root of the number of fields. It describes variation across the initial fields and cannot account for states that no chain visited.

\subsection{Measuring the spatial error}
\label{sec:observables}

We compare the predictions with the samples in four ways, all at the same angular scales for every $N$. Two measures concern the strongest vortices, one the energy at each scale, and one the whole flow. We chose the spatial measures after exploratory simulations, which we do not report.

Theorem~\ref{thm:concentration} controls smoothed fields, so we smooth before comparing. Write $S_\tau=\exp(\tau\Delta)$ for heat smoothing. We choose $\tau=1/64$, so degree $\ell$ is multiplied by $\exp[-\ell(\ell+1)/64]$. All spatial comparisons use the 288 coefficients of degrees 1 through $q=16$, saved every tenth move. For the extrema and energy spectra we used all 8,000 saved states per case, with equal weight for each chain.

\paragraph{Strongest vortices.} For a state $w$ put $u=S_{1/64}P_{\le16}w$, where $P_{\le16}$ retains degrees up to 16. We average $\max_x u(x)$ and $\min_x u(x)$ separately over the retained states. The two errors are the absolute differences between those averages and the respective extrema of the smoothed prediction. We evaluate extrema on the same 48 by 96 grid for every sample and for the aligned prediction. Taking the extrema before averaging prevents an arbitrary orientation of the vortices from reducing their measured strength.

\paragraph{Energy at the wrong scale.} Write $e_\ell(w)=\|P_\ell w\|_2^2/[2\ell(\ell+1)]$ for the unsmoothed energy by degree and $\delta_\ell=e_\ell(w_{\rm pred})-\overline{e_\ell(w_N)}$, where the overbar denotes a sample mean. We used
\begin{equation}
 D_{\rm energy}=\frac1{2E_{\rm ref}}\left(\sum_{\ell=2}^{16}|\delta_\ell|
 +\left|\sum_{\ell=2}^{16}\delta_\ell\right|\right).
 \label{eq:tv}
\end{equation}
For equal total energies the final term accounts for all degrees above 16 as a single bin. With $E_{\rm ref}=E$ the statistic is the fraction of the energy that must change bins to reconcile the two spectra. Appendix~\ref{app:align} describes the reference value used in the calculation, which differs from $E$ by less than $0.009\%$.

\paragraph{Whole flow.} The average over all orientations is zero, so a mean flow only makes sense after alignment. We align a thinned subset of 248 smoothed states to their own mean, allowing rotations and reflections. Neither prediction plays any part in this alignment. With $\bar u$ the resulting sample mean, we score a prediction $u_{\rm pred}$ by
\begin{equation}
 D_{\rm flow}=\min_{R\in O(3)}
 \frac{\|u_{\rm pred}\circ R-\bar u\|_2}{\|\bar u\|_2}.
 \label{eq:flow}
\end{equation}
We align the prediction only after fixing $\bar u$. This comparison treats mirror images as equivalent and keeps the amplitude of the field. Appendix~\ref{app:align} gives the subset and the alignment procedure.

\paragraph{Paired comparison.} A theory wins a field if its error is strictly smaller. For each of these four measures, we count the wins among the 16 fields. For scale, under independent equiprobable signs the probability of at least 13 wins among 16 fields is $697/65536\simeq0.0106$, and that of at least 13 among 15 is $121/32768\simeq0.0037$. These reference probabilities apply to one measure at one size. We do not combine them across measures or sizes, which share the same fields.

We repeat the two vortex comparisons with the extrema of the aligned mean. To assess change between $N=128$ and $256$, we use the 15 fields other than field 2 at both sizes. We describe an error as decreasing if the mean paired change is below zero by more than twice its standard error across fields.

\subsection{Kurtosis and the resolution series}
\label{sec:kurtosis}

The spatial measures need aligned or saved fields. The kurtosis is a single number that we can record at every move, and it needs no alignment. For smoothing time $\tau$ it is
\begin{equation}
 \kappa_\tau(w)=\frac{\langle(S_\tau w)^4\rangle}
 {\langle(S_\tau w)^2\rangle^2}
 \label{eq:kappa}
\end{equation}
It increases as strong vorticity becomes more spatially localized. We evaluated it using all the available matrix degrees and a grid of 48 Gauss--Legendre nodes and 96 longitudes. We compare the mean of this statistic with its value on a maximizing field. Averaging the vorticity first would give a different observable. At $N=96$ we also double the smoothing time and compare the degree-two energy fraction $p_2$.

The same protocol covers the smaller sizes $N=32,48,64$. We use them to study the trend with resolution and report the four spatial measures in detail at the three largest sizes.

\section{Numerical accuracy and computational cost}
\label{sec:checks}

Before comparing the predictions with samples, we ask how accurately the solver computes them. We check the derivatives of the matrix integral, the sensitivity to the harmonic cutoff, and the residuals of the stationary equations, and report the time per search. These checks assess the accuracy of individual solutions.

\subsection{Checking derivatives of the matrix integral}

The derivatives we use in Newton iteration agree with finite differences. We tested them for the spectrum of field 15 at $N=32$, $64$, and $96$ in a fixed random direction. The largest absolute error in the first derivative was below $4.0\times10^{-11}$, and the largest relative error in the action of the Hessian was below $1.7\times10^{-9}$. Appendix~\ref{app:derivatives} gives the step sizes.

\subsection{Refining the harmonic cutoff at fixed matrix size}
\label{sec:refinement}

How much would the predictions change if we kept more harmonics? We increased the cutoff from 20 to 28 and then to 32 in ten combinations of field and size. For field 15 at $N=96,104,112$ and field 2 at $N=128,256$ we followed both matrix maxima. For fields 1, 7, 11, 13, and 16 at $N=128$ we followed one. We also followed one MRS solution in each case. At each increase, we extended the preceding solution by zero, repeated the optimization, and checked the constrained curvature. The searches used no sampled flows.

We required the change from degree 28 to 32 to be below $0.01$ in smoothed kurtosis and below $1\%$ in relative root mean square for each full field. Two solutions can differ by a small rotation that has no physical meaning, so we remove it before comparing them. For successive unsmoothed predictions $u$ and $v$, let $D_v$ be the three infinitesimal rotation directions at the finer solution. We minimize $\|r\|_2$ for $r=u-v-D_v\theta$ over $\theta\in\mathbb R^3$ and report $\|r\|_2/\|v\|_2$. After a preliminary check of field 15 at $N=96$ we added $\|P_{\le16}r\|_2/\|P_{\le16}v\|_2$ to isolate changes on the saved scales. Both use the same fitted rotation. This local adjustment differs from the full alignment in \eqref{eq:flow}.

\begin{table}[htbp]
\centering
\caption{Sensitivity to increasing the solver cutoff from 28 to 32 at fixed $N$. The last three rows give maxima over the solutions tested. The low-degree check was added after the first refinement of field 15.}
\label{tab:cutoff}
\small
\begin{tabular}{lrr}
\toprule
Quantity & Matrix & MRS\\
\midrule
Candidate maxima & 15 & 10\\
Full fields missing the $1\%$ tolerance & 11 & 1\\
Largest relative change in the full field & $2.883\%$ & $1.270\%$\\
Largest relative change through degree 16 & $0.035\%$ & $0.004\%$\\
Largest absolute change in $\kappa_{1/64}$ & 0.0010 & 0.0002\\
\bottomrule
\end{tabular}
\end{table}

The kurtosis and the large scales are well resolved. The finest scales need more harmonics (Table~\ref{tab:cutoff}). Every kurtosis met the tolerance, while 11 of the 15 matrix solutions missed the full-field target. The added harmonics account for this. In each failure, the norm of degrees 29 through 32 alone exceeded $1\%$ of the finer solution's norm. For example, the high-kurtosis solution for field 15 at $N=96$ changed by $1.631\%$ in the full field and by $0.004\%$ through degree 16 (Appendix~\ref{app:refinement}).

The smoothed quantities are less sensitive because heat smoothing suppresses the new degrees. For a fixed field $u$, orthogonality gives
\[
 \|(I-P_{\le p})S_{1/64}u\|_2\le e^{-(p+1)(p+2)/64}\|u\|_2
 \qquad (u\in L^2_0).
\]
The factor is less than $0.000733$ at $p=20$. Reoptimizing can also change the retained coefficients, so we compared the degree-20 predictions directly with the degree-32 solutions. After smoothing and restriction to degrees 1 through 16, the relative difference in the stored orientations was at most $0.052\%$ over the 15 matrix solutions. The cutoff therefore contributes little to the spatial errors reported below.

For the five pairs of competing maxima we also required changes below $0.1$ in the scaled entropy difference and $0.2$ in the approximate log odds of Section~\ref{sec:weights} between degrees 28 and 32. All five pairs met both criteria. The ranking can be less stable at lower cutoffs, as field 15 illustrates in Section~\ref{sec:two}.

\subsection{Elapsed time and constraint residuals}
\label{sec:timings}

The timing study repeated the vortex searches at four sizes with four starting patterns per field and theory. All 512 searches reached a candidate maximum. Across the stored solutions the largest relative energy residual was below $9.61\times10^{-9}$ and the largest absolute degree-one coefficient was below $8.44\times10^{-9}$. These runs used two linearized energy steps, followed by an ascent iteration that replaces the tangent curvature eigenvalues by negative magnitudes, with a floor of $10^{-4}$ on the magnitudes. The final Newton and curvature tests were unchanged.

\begin{table}[htbp]
\centering
\caption{Elapsed seconds per search at $p=20$. Each entry summarizes 64 starts, four for each of 16 vortex fields. The middle half of the observations lies between the reported quartiles. The precision column gives the initial working precision for the matrix integral.}
\label{tab:time}
\small
\begin{tabular}{rrrrrr}
\toprule
 & & \multicolumn{2}{c}{Matrix entropy} & \multicolumn{2}{c}{MRS}\\
\cmidrule(lr){3-4}\cmidrule(lr){5-6}
$N$ & Bits & Median & Quartiles & Median & Quartiles\\
\midrule
32  & 1000 & 1.84   & 1.64--2.24     & 1.39 & 1.20--1.54\\
48  & 1200 & 4.06   & 3.60--5.88     & 1.84 & 1.56--2.10\\
64  & 1550 & 9.45   & 7.26--12.70    & 2.20 & 1.96--2.52\\
128 & 2950 & 112.34 & 76.76--176.33  & 3.22 & 2.70--3.91\\
\bottomrule
\end{tabular}
\end{table}

The median matrix search took about 12 times as long at $N=128$ as at $N=64$ (Table~\ref{tab:time}). The recorded times include initialization, the search, any retries, and the local fluctuation calculation. The runs used up to eight concurrent searches on an Apple M1 Pro with ten CPU cores and 16 GiB of memory.

The original matrix searches at $N=256$ started with 7,400 bits of precision and used continuation from smaller sizes. We omit these timings because the continuation searches differ from the four-start experiments in Table~\ref{tab:time}.

\section{Comparison with the sampled equilibria}
\label{sec:results}

We now compare the predictions with the samples. We first compare the vortex fields at fixed resolution, then ask how the spatial errors and the kurtosis change with $N$. Section~\ref{sec:smooth} repeats the comparison on smoother fields. The errors throughout this section use the original forecasts, including those for fields where further searches found additional maxima.

\subsection{Spatial accuracy at fixed resolution}
\label{sec:structure}

On the vortex fields, matrix entropy has the smallest mean error across all four spatial measures, and it wins on at least 13 fields at each resolution ($N=96$, $128$, and $256$) (Table~\ref{tab:four}). For the whole flow at $N=256$, the mean relative error over the 15 vortex fields other than field 2 was $1.83\%$, against $30.32\%$ for MRS, and matrix entropy was closer on every field. The closest contest was the negative vortex, where matrix entropy won 13 of 16 fields at $N=96$ and $128$ and 13 of 15 at $256$. The 12 wins in the lower block at $N=128$ refer to the smaller set used to measure change with resolution.

\begin{table}[htbp]
\centering
\caption{Mean errors and counts of fields on which matrix entropy is closer. The upper block gives the paired tests on all 16 fields. The lower block excludes field 2 at both sizes. The percentage errors use \eqref{eq:tv} and \eqref{eq:flow}.}
\label{tab:four}
\small
\begin{tabular}{lrrrrrr}
\toprule
 & \multicolumn{3}{c}{$N=96$} & \multicolumn{3}{c}{$N=128$}\\
\cmidrule(lr){2-4}\cmidrule(lr){5-7}
All 16 fields & Matrix & MRS & Wins & Matrix & MRS & Wins\\
\midrule
Positive vortex & 0.035 & 0.792 & 16 & 0.031 & 0.790 & 16\\
Negative vortex & 0.064 & 0.593 & 13 & 0.059 & 0.599 & 13\\
Energy by scale & $1.25\%$ & $9.51\%$ & 16 & $0.68\%$ & $9.33\%$ & 16\\
Whole flow & $5.20\%$ & $30.47\%$ & 16 & $4.07\%$ & $30.09\%$ & 16\\
\midrule
 & \multicolumn{3}{c}{$N=128$} & \multicolumn{3}{c}{$N=256$}\\
\cmidrule(lr){2-4}\cmidrule(lr){5-7}
Matched 15 fields & Matrix & MRS & Wins & Matrix & MRS & Wins\\
\midrule
Positive vortex & 0.0305 & 0.7974 & 15 & 0.0202 & 0.7792 & 15\\
Negative vortex & 0.0622 & 0.5892 & 12 & 0.0199 & 0.5924 & 13\\
Energy by scale & $0.680\%$ & $9.401\%$ & 15 & $0.313\%$ & $9.199\%$ & 15\\
Whole flow & $4.10\%$ & $30.33\%$ & 15 & $1.83\%$ & $30.32\%$ & 15\\
\bottomrule
\end{tabular}
\end{table}

The conclusion does not depend on leaving out field 2. With its higher-kurtosis forecast at $N=256$ included, the mean whole-flow errors are $2.31\%$ for matrix entropy and $30.08\%$ for MRS. Matrix entropy then wins 16, 14, 16, and 16 fields in the order of Table~\ref{tab:four}. Section~\ref{sec:fieldtwo} examines why the choice between two matrix predictions matters for this field.

\paragraph{Why MRS falls short.} The vortices in the MRS solutions are too weak. At $N=128$ the sampled maximum averaged $2.13$ across fields, compared with $2.12$ for matrix entropy and $1.34$ for MRS. The mean minimum was $-1.77$ in the samples, $-1.71$ for matrix entropy, and $-1.17$ for MRS.

The energy distribution helps explain why. MRS puts $95.2\%$ of the kinetic energy in degree two, whereas the samples have $85.9\%$. That excess accounts for almost the entire spectral discrepancy. It leaves only about a twentieth of the energy for the higher degrees that sharpen the vortices. Matrix entropy leaves about $13.6\%$ outside degree two, close to the sampled $14.1\%$.

\paragraph{Where MRS does better.} MRS is closer on the negative vortex when that vortex is weak. At both $N=96$ and $128$ it was closer in fields 7, 13, and 14, which have the three weakest negative minima. At $N=128$ their magnitudes ranged from $0.37$ to $0.67$, compared with at least $1.29$ in the other 13 fields. At $N=256$ only fields 7 and 14 favored MRS.

\begin{figure}[tbp]
\centering
\includegraphics[width=\linewidth]{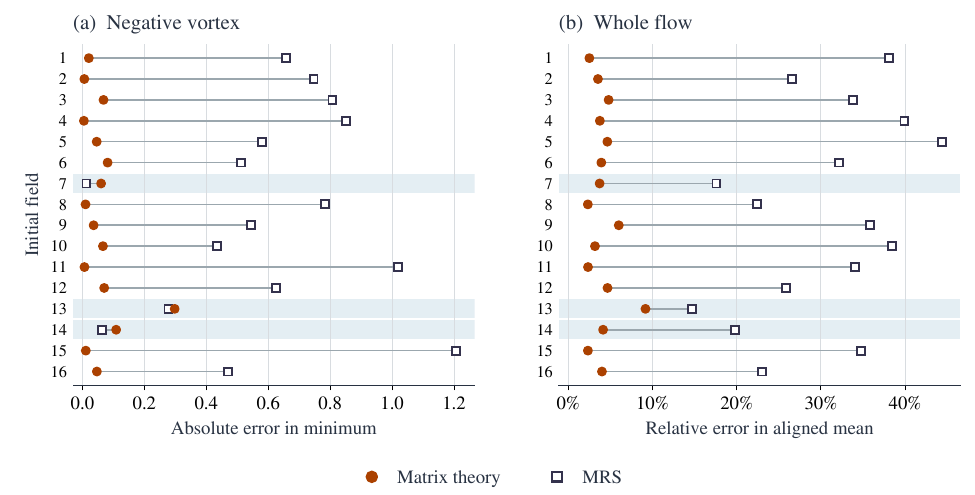}
\caption{Paired errors at $N=128$. Each line joins the two predictions for one field. Smaller errors lie to the left. The shaded rows mark the three fields on which MRS was closer for the negative vortex. Matrix entropy was closer in the whole-flow comparison in all three.}
\label{fig:paired}
\end{figure}

Field 13 is the hardest case for matrix entropy. MRS wins there on the negative vortex at $N=128$, but only just, and both theories are far from the samples. The sampled minimum averages $-0.67$, while matrix entropy predicts $-0.37$ and MRS predicts $-0.39$. This field also has the largest whole-flow error for matrix entropy, $9.17\%$, and the smallest for MRS, $14.66\%$ (Figure~\ref{fig:paired}).

\paragraph{Robustness.} The result survives a change in how we measure the vortices. The average of the maxima can exceed the maximum of the aligned average, which might favor the matrix prediction. We therefore repeated the vortex tests with the extrema of the aligned mean. At $N=96$ and $128$, matrix entropy was then closer in 16 fields for the maximum and 14 for the minimum. At $N=256$ it was closer for both extrema in all 15 fields other than field 2.

The result does not depend on which chains we pool either. We scored each chain separately at $N=96,128,256$. For the two extrema and the energy spectrum, all eight chains gave the same decisions as the field average in every case.

\subsection{Matrix size and antipodal asymmetry}
\label{sec:resolution}

\begin{figure}[tbp]
\centering
\includegraphics[width=\linewidth]{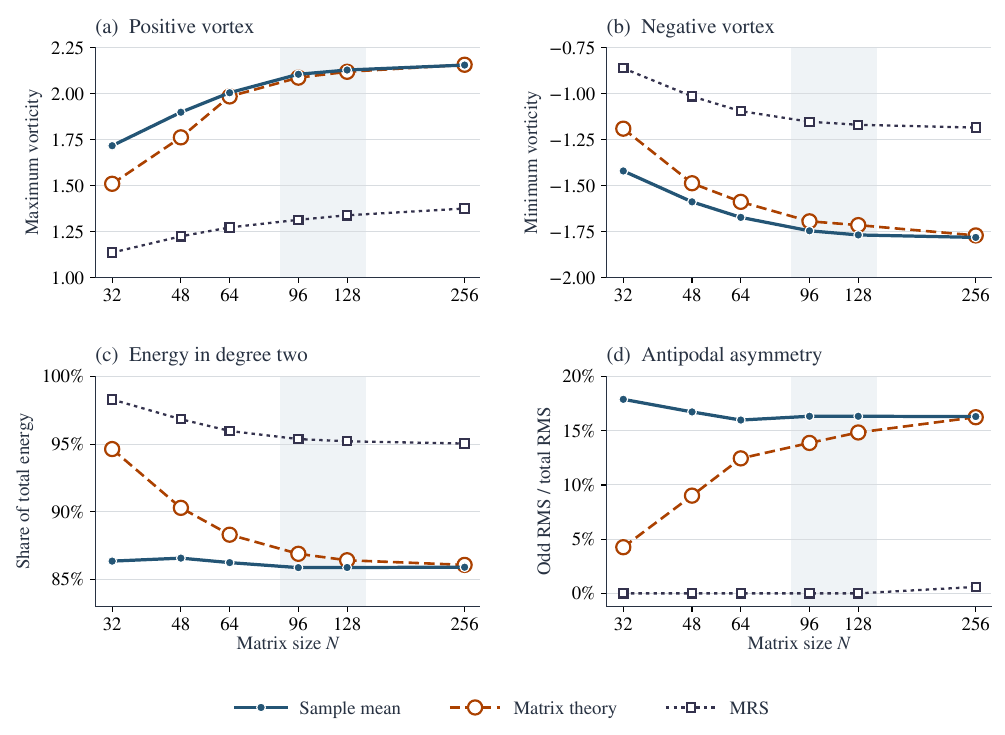}
\caption{Means over all 16 fields, including the higher-kurtosis forecast for field 2 at $N=256$. Panels (a) and (b) give smoothed vorticity extrema taken before averaging over sampled states. Panel (c) gives the unsmoothed degree-two share of the prescribed energy. Panel (d) gives the antipodal asymmetry of the smoothed predictions and aligned sample means. Shading marks $N=96$ and $128$. The horizontal axis is logarithmic.}
\label{fig:resolution}
\end{figure}

How do the errors change with resolution? As $N$ increased, the sampled vortices grew stronger while the quadrupole kept about $86\%$ of the energy (Figure~\ref{fig:resolution}a--c). Matrix entropy approaches this share from above. Its prediction fell from $94.6\%$ at $N=32$ to $86.4\%$ at $128$ and $86.1\%$ at $256$. MRS does not, and still placed $95.0\%$ in the quadrupole at $N=256$.

\paragraph{Error against matrix size.} From $N=32$ through $128$ the mean matrix error fell at every step on all four measures. For the whole flow it fell from $17.95\%$ to $4.07\%$, while the MRS error stayed between $28.97\%$ and $30.47\%$. On the matched 15 fields the matrix error fell by a further $2.27$ percentage points at $N=256$ (Table~\ref{tab:changes}).

\begin{table}[htbp]
\centering
\caption{Change in mean error, with the paired standard error across fields in parentheses. A negative value means that the error fell. The first comparison uses all 16 vortex fields and the second uses the same 15 fields at both sizes, excluding field 2. The last two rows give percentage points.}
\label{tab:changes}
\small
\begin{tabular}{lrrrr}
\toprule
 & \multicolumn{2}{c}{$N=96$ to $128$} & \multicolumn{2}{c}{$N=128$ to $256$}\\
\cmidrule(lr){2-3}\cmidrule(lr){4-5}
Observable & Matrix & MRS & Matrix & MRS\\
\midrule
Positive vortex & $-0.0046$ ($0.0034$) & $-0.0016$ ($0.0169$) & $-0.0103$ ($0.0053$) & $-0.0182$ ($0.0364$)\\
Negative vortex & $-0.0055$ ($0.0076$) & $+0.0058$ ($0.0157$) & $-0.0423$ ($0.0185$) & $+0.0032$ ($0.0232$)\\
Energy by scale & $-0.57$ ($0.14$) & $-0.17$ ($0.20$) & $-0.37$ ($0.14$) & $-0.20$ ($0.09$)\\
Whole flow & $-1.14$ ($0.28$) & $-0.38$ ($0.81$) & $-2.27$ ($0.53$) & $-0.01$ ($0.44$)\\
\bottomrule
\end{tabular}
\end{table}

For matrix entropy, three of the four reductions from $N=128$ to $256$ on the matched fields exceeded two paired standard errors. The positive vortex just missed this criterion, with a reduction of $0.01030$ and standard error $0.00533$. Including field 2, the mean positive-vortex error rose slightly, from $0.0306$ to $0.0314$. The whole-flow error still fell by $1.76$ percentage points with standard error $0.71$.

For MRS no decrease from $N=96$ to $128$ exceeded two paired standard errors. From $128$ to $256$ only the energy error did.

To gauge the variation between starting patterns, we compared the means of the prolate and oblate groups after alignment. Half their distance relative to the norm of the pooled mean averaged $1.02\%$ at $N=96$ and $0.88\%$ at $128$. Appendix~\ref{app:align} checks the sensitivity to the alignment procedure.

\paragraph{Unequal vortices at opposite points.} MRS also misses the unequal strengths of the two negative vortices in field 15 (Figure~\ref{fig:maps}). The quadrupole alone cannot explain them. Every even spherical harmonic takes equal values at opposite points $x$ and $-x$, so only the odd harmonics contribute to the difference. We measure this antipodal asymmetry by the ratio of the root mean square amplitude of the odd component to that of the full smoothed field,
\[
 u_{\rm odd}(x)=\frac{u(x)-u(-x)}{2},\qquad
 \mathcal A(u)=\frac{\|u_{\rm odd}\|_2}{\|u\|_2}
 =\left(\frac{\sum_{\ell\ {\rm odd}}\|P_\ell u\|_2^2}{\sum_\ell\|P_\ell u\|_2^2}\right)^{1/2}.
\]
In field 15 at $N=128$, the sampled values of $-2.32$ and $-0.96$ share an even component of $-1.64$. The odd component strengthens one vortex by $0.68$ and weakens its partner by the same amount. Matrix entropy predicts a change of $0.69$ in each direction, and MRS predicts none.

The same pattern holds across the vortex fields. At $N=256$ the mean odd fraction was $16.31\%$ in the aligned sample means, $16.25\%$ in the matrix forecasts, and $0.59\%$ in MRS (Figure~\ref{fig:resolution}d). We computed $\mathcal A$ for each field before averaging.

Every MRS solution found through $N=128$ was antipodally symmetric to numerical precision. At $N=256$ field 11 was the one exception. Even there the odd fraction was $9.49\%$ for MRS, compared with $32.46\%$ in the aligned sample mean and $28.68\%$ in the original matrix forecast. Section~\ref{sec:eleven} examines the variation between chains behind this average.

\subsection{Kurtosis forecasts}
\label{sec:forecast}

The kurtosis comparison gives the same ranking. The matrix forecast gave the smaller absolute error in $\kappa_{1/64}$ in 95 of the 96 vortex cases. The exception was field 11 at $N=32$, where both forecasts were well below the sampled mean of $8.059$. MRS predicted $6.721$ and matrix entropy $6.691$.

\begin{figure}[tbp]
\centering
\includegraphics[width=\linewidth]{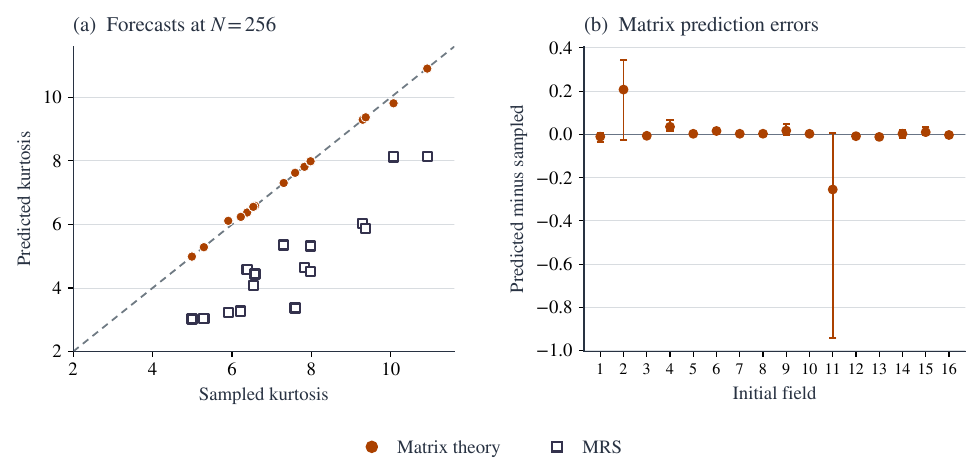}
\caption{Kurtosis forecasts for all 16 vortex fields at $N=256$. The dashed line in (a) represents exact agreement. In (b) each point gives the matrix forecast minus the pooled mean. The bars span the differences obtained from the eight separate chain means. The wide ranges in fields 2 and 11 reflect persistent differences between chains.}
\label{fig:predictions}
\end{figure}

At $N=128$ and $256$ the mean absolute matrix error was $0.031$ and $0.037$ (Table~\ref{tab:kurt}). At $N=256$ the mean forecast and mean observation nearly coincide, but this hides two large errors of opposite sign. Matrix entropy overpredicted field 2 by $0.207$ and underpredicted field 11 by $0.255$. Together these fields account for $77.7\%$ of the total absolute matrix error (Figure~\ref{fig:predictions}). Both fields turn out to have several entropy maxima, and Section~\ref{sec:two} examines them.

\begin{table}[htbp]
\centering
\caption{Forecasts and samples averaged over all 16 vortex fields. The mean absolute errors (MAE) are computed before averaging over fields. The degree-two share uses unsmoothed energy. The forecast for field 11 at $N=256$ remains $9.813$ throughout.}
\label{tab:kurt}
\small
\begin{tabular}{rlrrrrr}
\toprule
$N$ & Observable & Sampled & Matrix & MRS & Matrix MAE & MRS MAE\\
\midrule
32 & $\kappa_{1/64}$ & 4.891 & 4.676 & 3.224 & 0.294 & 1.668\\
48 & $\kappa_{1/64}$ & 6.276 & 6.269 & 3.931 & 0.104 & 2.345\\
64 & $\kappa_{1/64}$ & 6.900 & 6.874 & 4.340 & 0.063 & 2.561\\
96 & $\kappa_{1/64}$ & 7.343 & 7.348 & 4.641 & 0.042 & 2.703\\
128 & $\kappa_{1/64}$ & 7.448 & 7.469 & 4.722 & 0.031 & 2.725\\
256 & $\kappa_{1/64}$ & 7.514 & 7.515 & 4.813 & 0.037 & 2.701\\
\midrule
96 & $\kappa_{1/32}$ & 5.030 & 5.029 & 3.692 & 0.023 & 1.338\\
96 & Degree-two share & 0.8587 & 0.8689 & 0.9537 & 0.0102 & 0.0951\\
\bottomrule
\end{tabular}
\end{table}

The ranking also holds when the smoothing time doubles (Table~\ref{tab:kurt}). Both theories overpredict the energy share in degree two for all 16 fields at $N=96$. The mean error is $1.0$ percentage points for matrix entropy and $9.5$ for MRS.

\begin{figure}[tbp]
\centering
\includegraphics[width=\linewidth]{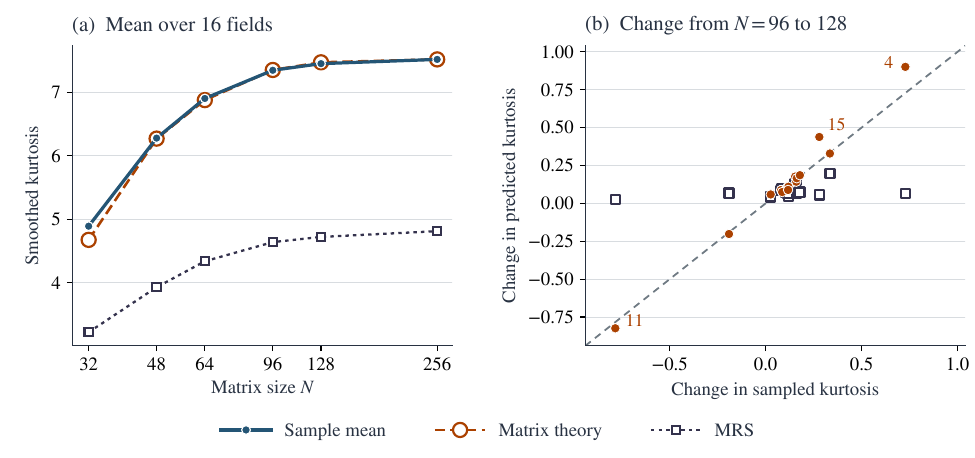}
\caption{Kurtosis at smoothing time $1/64$. Panel (a) shows means over all 16 vortex fields on a logarithmic size axis. Rings mark the matrix predictions at each size. Panel (b) compares the predicted and sampled changes from $N=96$ to $128$ field by field. Labels identify fields 4, 11, and 15.}
\label{fig:sizes}
\end{figure}

At $N=96,128,256$ the matrix prediction was closer for every one of the 128 individual chain means at each size. The ordering therefore survives changes in the relative weight of the observed chains.

The mean also hides changes of opposite signs, and matrix entropy predicts them. Between $N=96$ and $128$ the sampled kurtosis decreased in fields 8 and 11 and increased in the other 14. The matrix predictions gave the observed sign in all 16 cases, including the drop of about $0.78$ in field 11. MRS predicted an increase in every case. The mean absolute error in the change was $0.034$ for matrix entropy and $0.160$ for MRS (Figure~\ref{fig:sizes}b).

The MRS error shows no trend at the largest sizes. Its mean absolute value rose by $0.023$ from $N=96$ to $128$ and fell by $0.024$ from $128$ to $256$. The paired standard errors were $0.072$ and $0.064$, respectively, so neither change exceeds its standard error.

\subsection{A second family of smooth initial fields}
\label{sec:smooth}

The vortex fields begin with concentrated vorticity, which might favor one theory. We therefore repeated the comparison on 16 smooth fields. We drew independent Gaussian coefficients with equal variance in an orthonormal real basis of degrees 2 through 8, then normalized each field to unit root mean square.

We used the ascent iteration of Section~\ref{sec:timings} after trials on eight cases. For the matrix search at $N=128$ we used two fresh patterns and continued the solution from $N=96$. The other searches used four starts. Each field, size, and theory yielded one distinct maximum, so there were no competing solutions to rank.

\begin{table}[htbp]
\centering
\caption{Smoothed kurtosis at time $1/64$ and relative whole-flow errors for the 16 smooth fields. The two MAE columns refer to kurtosis.}
\label{tab:smooth}
\small
\begin{tabular}{rrrrrrrr}
\toprule
 & \multicolumn{3}{c}{Mean kurtosis} & \multicolumn{2}{c}{MAE} & \multicolumn{2}{c}{Whole-flow error}\\
\cmidrule(lr){2-4}\cmidrule(lr){5-6}\cmidrule(lr){7-8}
$N$ & Sampled & Matrix & MRS & Matrix & MRS & Matrix & MRS\\
\midrule
32 & 2.325 & 2.145 & 1.974 & 0.180 & 0.351 & $26.96\%$ & $39.00\%$\\
48 & 2.492 & 2.397 & 2.047 & 0.095 & 0.445 & $14.18\%$ & $31.37\%$\\
64 & 2.623 & 2.560 & 2.092 & 0.063 & 0.531 & $9.38\%$ & $29.33\%$\\
96 & 2.737 & 2.703 & 2.128 & 0.035 & 0.610 & $5.87\%$ & $28.33\%$\\
128 & 2.776 & 2.753 & 2.144 & 0.024 & 0.633 & $4.66\%$ & $26.03\%$\\
\bottomrule
\end{tabular}
\end{table}

For both kurtosis and the whole flow, matrix entropy gave the smaller error in all 80 cases (Table~\ref{tab:smooth}). At $N=128$ its mean absolute kurtosis error was $0.024$. The MRS kurtosis error rose by $0.0232$ from $N=96$ to $128$ with paired standard error $0.0044$.

At $N=32$ the two theories predict the energy by degree about equally well. MRS was closer for 12 of the 16 smooth fields, with mean errors of $10.44\%$ for MRS and $10.47\%$ for matrix entropy.

\section{Competing states and sampling reliability}
\label{sec:two}

So far we have compared one predicted flow per field with one sampled average. That comparison breaks down when the equilibrium has several competing flows. A sample mean can then fall between two flows that the chain visits often and resemble neither of them. We therefore ask two separate questions. Do the predicted flows occur in the samples? And do the chains switch often enough to estimate their relative weights?

Three fields illustrate the possible answers. In field 15 at $N=96$ the samples contain both predicted flows and the chains switch between them, though not often. In field 2 at $N=256$ each chain stayed near one of two flows for almost the whole run. In field 11 at $N=256$ the disagreement between chains led us to search for maxima that the original solver had missed.

\subsection{Locating the peaks in field 15}

\begin{figure}[!htbp]
\centering
\includegraphics[width=\linewidth]{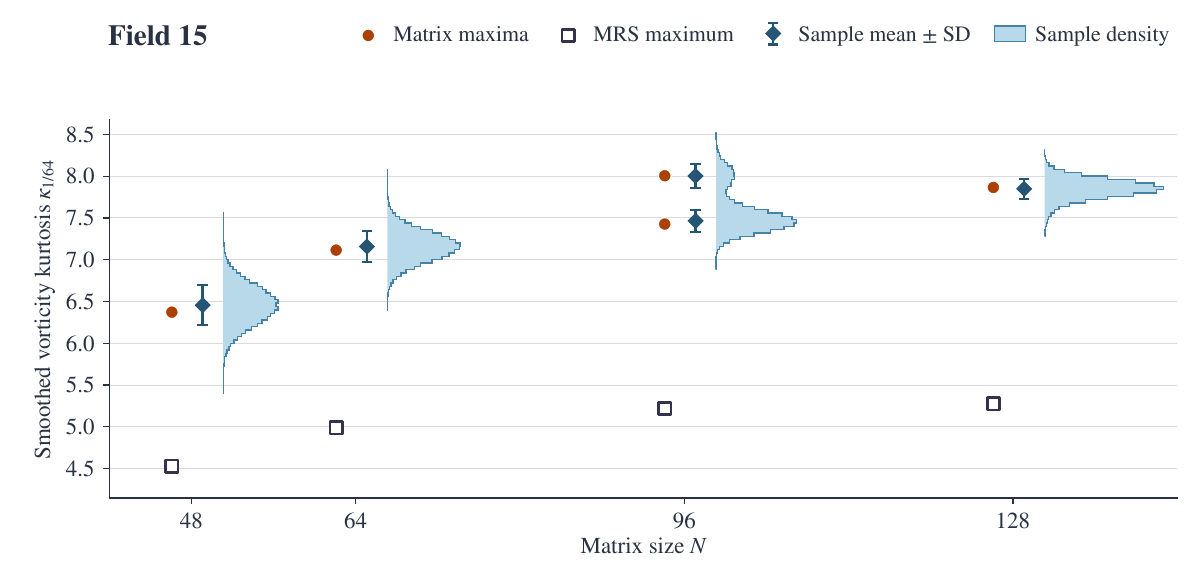}
\caption{Smoothed kurtosis of vortex field 15. Circles and squares mark local entropy maxima for the matrix and MRS theories. Each shaded histogram uses all 80,000 retained draws at that size. Diamonds and bars show the mean and standard deviation of individual draws. At $N=96$ we group the 26th draw of each complete 50-move window according to whether the window mean exceeds $7.75$.}
\label{fig:field}
\end{figure}

The search for field 15 found two matrix maxima at $N=96$, and the sampled kurtosis has a peak close to each (Figure~\ref{fig:field}). At $N=48$, $64$, and $128$ the search found one maximum, close to the sample mean. The MRS searches gave one maximum with substantially lower kurtosis at each size.

At $N=96$ the pooled mean of $7.569$ lies between the two predictions and describes neither state. Grouping draws by a running mean separates them. The two groups have kurtoses of $7.465$ and $8.002$, close to the predicted $7.427$ and $8.005$. The predicted degree-two energy shares were $0.846$ and $0.794$, respectively. The higher-kurtosis state therefore carries more energy at smaller scales.

At $N=128$ all eight starts of the matrix search found the same maximum, with kurtosis $7.865$. The sampled mean was $7.848$, compared with $5.274$ for MRS. The histogram shows one dominant peak, although a tail ESS of 379 for kurtosis triggered a warning.

\subsection{Estimating relative weights}
\label{sec:weights}

To predict how two competing states share the probability, we use an approximate calculation that includes the spread around each local maximum. For a regular maximum with three independent rotation directions, let $\mu_i$ be the eigenvalues of $Q$ in \eqref{eq:curvature} after dropping the three closest to zero. We use the following Gaussian approximation to the log weight, up to a common constant,
\begin{equation}
 A(w)=N^2 S_p(w)-\tfrac12\sum_i\log(-\mu_i)
 -\tfrac12\log\det C-\log\|Kw\|_2
 +\tfrac12\log\det(D_w^\mathsf T D_w).
 \label{eq:weight}
\end{equation}
Here $D_w$ contains the rotation directions defined in Section~\ref{sec:refinement}. The first term is the entropy. The curvature term measures the local spread, the determinant of $C$ comes from the tilted covariance, and the last two factors account for the energy constraint and rotations. The formula assumes negative curvature in the remaining directions and can be sensitive to nearly flat directions or extra symmetries. We use it as a numerical approximation that goes beyond the leading exponential rate.

The two states of field 15 at $N=96$ have nearly equal entropy, so their ranking is sensitive to the cutoff. We subtract the lower-kurtosis value from the higher one. The scaled entropy difference $N^2\Delta S_p$ changed from $+0.429$ at $p=10$ to $-0.376$ at $p=20$, which reverses the ranking. By $p=28$ and $32$ it had settled at $-0.284$ and $-0.279$. The corresponding log odds $\Delta A$ at the last two cutoffs were $-1.070$ and $-1.065$. Both changes met the refinement tolerances in Section~\ref{sec:refinement}. The predicted share of the higher state, $(1+\exp(-\Delta A))^{-1}$, rose from about $0.24$ at degree 20 to $0.256$ at degree 32.

\subsection{How often does field 15 visit each state?}
\label{sec:visits}

To measure the share of time in each state, we average the kurtosis over every window of 50 consecutive moves and call the window high if its mean exceeds $7.75$. We count a switch when this running mean crosses from more than $0.15$ below the threshold to more than $0.15$ above it, or the reverse. We compute the fraction of high windows in each chain and report the mean and standard error of the eight values, since adjacent windows overlap and only the chains are independent.

At $N=96$ the chains spent $19.4\%$ of their windows in the higher-kurtosis state, with a standard error of $5.1$ percentage points. The predicted share of $24.2\%$ at degree 20 and $25.6\%$ at degree 32 lies within $1.3$ standard errors.

The precision of this test of the approximation \eqref{eq:weight} is set by the number of switches. We counted 25 in all, and the share ranged from zero to $38.6\%$ across the eight chains. For kurtosis $\widehat R=1.075$ and the bulk ESS was 70, so the standard error may itself be too small. Moving the threshold by $\pm0.05$ changed the share by less than $0.6$ percentage points. Appendix~\ref{app:rare} repeats the estimate with a different observable.

The state means in Figure~\ref{fig:field} are easier to estimate than their relative weights. A single long visit to a state fixes its mean flow, whereas its share of the probability depends on many switches.

\subsection{Two spatial patterns in field 2}
\label{sec:fieldtwo}

Field 2 is a harder case, because the chains hardly switch at all. At $N=256$ its two matrix predictions have kurtoses $5.776$ and $6.113$. The chains sampled both ranges, but individual chains spent almost all their time in just one (Figure~\ref{fig:continuation}). Five chains had no 50-move window with a mean above the midpoint $5.944$. In the other three, at least $98\%$ of windows were above it.

\begin{figure}[!t]
\centering
\includegraphics[width=.72\linewidth]{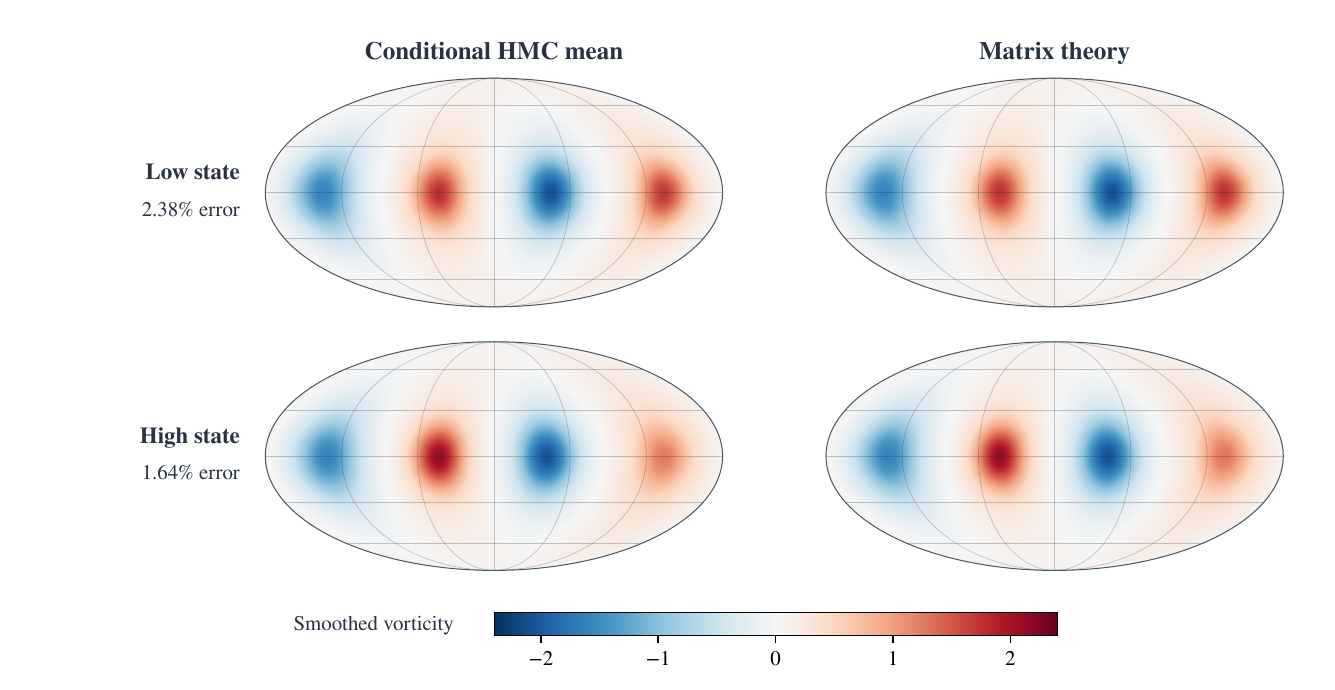}
\caption{Field 2 at $N=256$. For each kurtosis class we aligned 240 saved states to their own mean, then aligned the corresponding matrix prediction to that mean. Both columns use the same orientation within each row and the same color scale throughout. Percentages give the relative error \eqref{eq:flow} after smoothing and restriction to degrees 1 through 16.}
\label{fig:fieldtwo}
\end{figure}

The original forecast is the higher state. Its error against the pooled aligned mean was $9.46\%$, compared with $7.79\%$ for the lower state and $26.42\%$ for MRS. The mixture of flows in the sample affects both matrix errors. A comparison within each state can test whether the predictions capture the difference in shape.

Do the two kurtosis classes correspond to different flows? They do. In an exploratory comparison, we grouped the saved states by the 50-move window centered on each saved move and aligned the two groups separately before fitting either prediction (Figure~\ref{fig:fieldtwo}). In the lower state the values at the two ends of the positive axis are nearly equal, $1.77$ and $1.70$, and matrix entropy predicts $1.74$ for both. In the higher state, they are $2.11$ and $1.24$, and matrix entropy predicts $2.10$ and $1.27$.

The matching predictions gave whole-flow errors of $2.38\%$ and $1.64\%$ for the low and high classes. Interchanging the predictions raised the errors to $15.34\%$ and $17.71\%$, and MRS gave $25.84\%$ and $29.96\%$. The chains started from randomly perturbed quadrupoles, so neither predicted flow was built into the starting states. The threshold between the classes does come from the theory. Appendix~\ref{app:selection} gives the selection and sensitivity checks.

The runs identify both flows in field 2, but the chains switch too rarely to measure how often each occurs. The mean high share was $37.0\%$ with a standard error of $18.1$ percentage points across chains, and this number mostly records that three of the eight chains settled in the higher state. With $\widehat R=1.680$ and a bulk ESS of $12.6$ for kurtosis, it cannot test the predicted high shares of $80.6\%$ at degree 20 and $86.6\%$ at degree 32.

\subsection{Four local maxima in field 11}
\label{sec:eleven}

In field 11 the chains also split into groups, but the original search had found only one maximum. This field gave the largest kurtosis error at $N=256$. The original prediction was $9.813$, close to the means of six chains, which ranged from $9.808$ to $9.925$. The other two chains, both from oblate starts, averaged $10.568$ and $10.753$. They remained separated from the first six through the final blocks (Figure~\ref{fig:eleven}). The pooled mean of $10.068$ obscures this split. For kurtosis, $\widehat R=1.964$ and the bulk ESS was $10.9$.

\paragraph{Searching from the samples.} Could the entropy search have missed another maximum? We restarted the solver from aligned means of individual chains and pairs of chains, keeping the original spectrum, energy, and angular momentum. Refining the original prediction recovered maximum A. The new searches found three more, B, C, and D. All four had negative curvature after removing the rotation directions at both $p=20$ and $32$ (Appendix~\ref{app:eleven}). Because these searches started from the samples, we keep A as the forecast in every comparison.

\begin{figure}[!htbp]
\centering
\includegraphics[width=\linewidth]{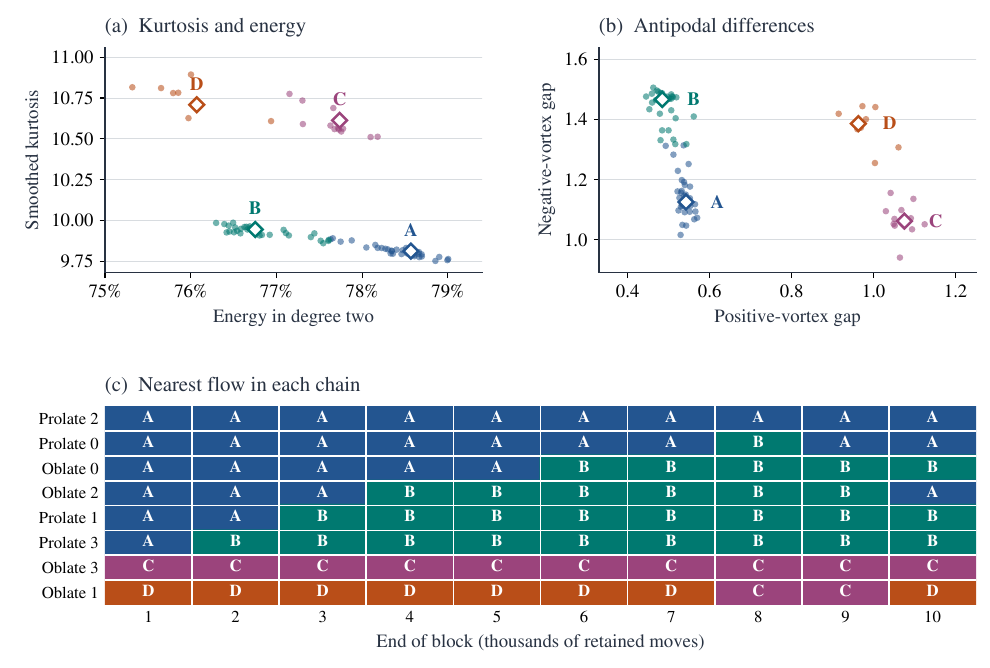}
\caption{Field 11 at $N=256$. Diamonds denote matrix solutions and dots denote block means. Panel (a) uses 1,000 consecutive draws per block. Panel (b) uses the 100 corresponding snapshots to average the absolute differences between opposite ends of each principal axis. Panel (c) gives the closest solution to each aligned block mean. The colors and letters come from the full flow comparison \eqref{eq:flow}.}
\label{fig:eleven}
\end{figure}

\paragraph{How the four flows differ.} The solutions form two pairs, which differ most clearly in the positive vortices (Figure~\ref{fig:eleven}b). The predicted gap between opposite ends of the positive axis is $0.48$--$0.54$ for A and B, and $0.96$--$1.08$ for C and D. Within each pair it is the negative vortices that distinguish the two solutions. The predicted negative gap is larger in B than in A and larger in D than in C. After alignment the four predictions differ from one another by $8.7$--$12.9\%$.

\paragraph{Which flows the chains visit.} The new solutions explain the two high-kurtosis chains. The relative errors of A against their aligned means were $8.73\%$ and $11.93\%$. Matching those means to C and D, respectively, reduced the errors to $1.36\%$ and $1.89\%$.

Dividing each chain into ten consecutive blocks shows which patterns persist through the run (Figure~\ref{fig:eleven}c). Each of the four solutions was the nearest pattern to at least eight block means (Table~\ref{tab:eleven}). Some chains changed their nearest solution within the pair A and B or within C and D. No chain had blocks assigned to both pairs. The block counts describe the sampled patterns and are not estimates of equilibrium weights.

\begin{table}[htbp]
\centering
\caption{Local maxima of field 11 at $N=256$. The first three numerical columns give the predicted kurtosis at $p=20$, the mean kurtosis of blocks assigned to that solution, and the number of such blocks. The error is the mean of \eqref{eq:flow} for those blocks. The last two columns give the scaled entropy difference from B at the stated cutoff.}
\label{tab:eleven}
\small
\begin{tabular}{lrrrrrr}
\toprule
 & \multicolumn{2}{c}{Kurtosis} & & & \multicolumn{2}{c}{$N^2(S_p-S_p(w_{\rm B}))$}\\
\cmidrule(lr){2-3}\cmidrule(lr){6-7}
Branch & Matrix & Blocks & Count & Flow error & $p=20$ & $p=32$\\
\midrule
A & 9.813 & 9.814 & 31 & $2.31\%$ & $-3.184$ & $-2.934$\\
B & 9.945 & 9.931 & 29 & $2.19\%$ & $0$ & $0$\\
C & 10.613 & 10.599 & 12 & $2.03\%$ & $-4.046$ & $-7.282$\\
D & 10.709 & 10.753 & 8 & $2.12\%$ & $-2.441$ & $-5.746$\\
\bottomrule
\end{tabular}
\end{table}

\subsection{Which solution of field 11 has the highest entropy?}
\label{sec:branches}

Where do these four maxima come from, and which one should the theory have predicted? The original prediction at $N=128$ belongs to a fifth branch, X. To see how it relates to the four solutions at $N=256$, we continued X forward and A through D backward, recomputing the spectrum at each matrix size. We tracked the shape of the flow under alignment because sorting the solutions by kurtosis can change their identities (Figure~\ref{fig:branches}).

\begin{figure}[!htbp]
\centering
\includegraphics[width=.86\linewidth]{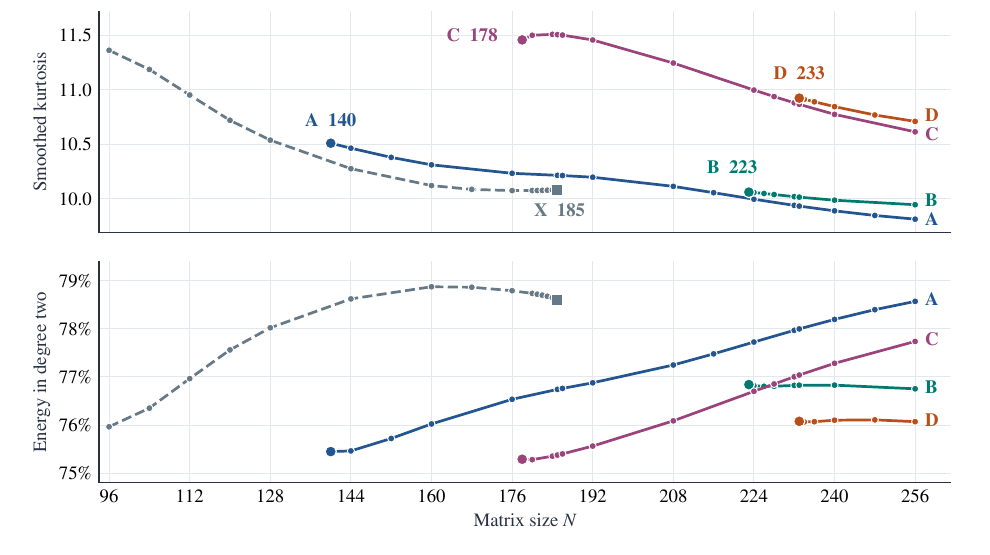}
\caption{Continuation of the local maxima for field 11. The upper panel shows smoothed kurtosis and the lower panel the fraction of unsmoothed energy in degree two. Large circles mark the first resolved maxima on A through D and the square marks the last on X. Each point is a stationary solution at an integer $N$. Lines guide the eye. The left end of X is the start of the plotted range.}
\label{fig:branches}
\end{figure}

\paragraph{Where the branches begin and end.} At $p=20$ we first resolved A at $N=140$ and C at $178$, while X was still present. X remained a local maximum through $185$. The search at $186$ found no nearby continuation of X, although A and C persisted. B first appeared at $223$ and D at $233$, where we found all four solutions together. These endpoints come from local tests against neighboring saddles, described in Appendix~\ref{app:eleven}.

\paragraph{Which branch leads.} To compare heights we subtract the largest entropy among the tracked solutions at the same $N$ and cutoff. With $\mathcal I_N$ denoting their labels, the plotted difference is
\begin{equation}
 \Delta_i(N,p)=N^2\left[S_p(w_i)-\max_{j\in\mathcal I_N}S_p(w_j)\right].
 \label{eq:branchgap}
\end{equation}
The factor $N^2$ puts the difference on the scale of the log integral. A zero means that a solution leads among those found.

\begin{figure}[!htbp]
\centering
\includegraphics[width=.86\linewidth]{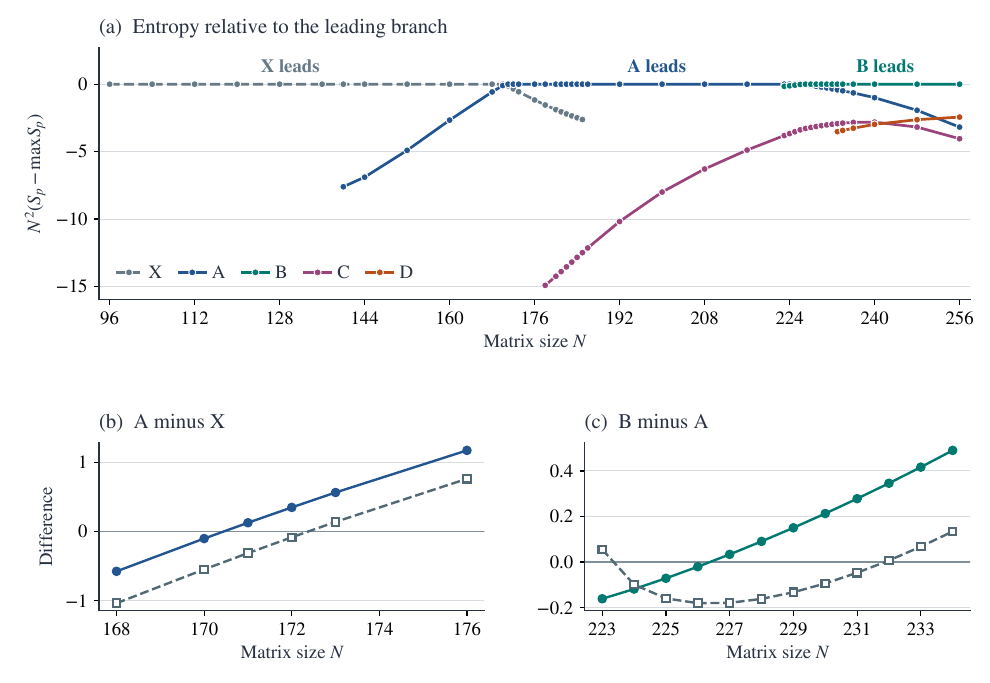}
\caption{Relative entropy of the tracked maxima of field 11 at $p=20$. The upper panel gives \eqref{eq:branchgap}. The lower panels show signed differences between the two contenders near each change of leader, with circles for $N^2S_p$ and open squares for the Gaussian approximation \eqref{eq:weight}. Each comparison uses solutions at the same matrix size.}
\label{fig:entropy}
\end{figure}

Among the 44 sizes tested at $p=20$, X led through $N=170$, A from $171$ through $226$, and B from $227$ through $256$ (Figure~\ref{fig:entropy}). Thus X lost the lead well before its last resolved maximum. Neither high-kurtosis branch led at any tested size, even though two chains at $N=256$ remained close to these branches.

\paragraph{How firm is the ranking?} The entropy ordering is more sensitive to the cutoff than the kurtosis. Raising $p$ to 32 changed each kurtosis at $N=256$ by less than $0.004$ but exchanged the order of A and D (Table~\ref{tab:eleven}). Near the first change of leader, the higher cutoff again gave A the lead at $N=171$. Near the second, B first led at $229$ by only $0.0021$ in scaled entropy.

The local Gaussian approximation \eqref{eq:weight} also changes the ranking. At $p=20$ it first favored A over X at $N=173$. It favored B briefly at its first resolved point, $223$, then A through $231$, and B from $232$ onward on the grid. A nearly flat direction can make the Gaussian factor large near an endpoint.

\section{Discussion}

For flows on the sphere with fixed vorticity levels, energy, and angular momentum, matrix entropy described the equilibrium of Zeitlin's model much better than MRS did on the fields we tested. Across the two families its forecast was closer to the sampled whole flow in all 176 cases and closer in smoothed kurtosis in 175. These cases come from 32 initial fields, each followed over several matrix sizes. We first ask what could explain the gap between the theories, then turn to the limits of the calculation and the sampling.

\paragraph{What explains the gap?} One possibility is the vorticity levels we gave to MRS. We used the matrix eigenvalues, and the levels of the original field are slightly different. We repeated the calculation at $N=128$ using 128 equal-area quantiles of the initial spherical vorticity, centered and normalized to unit root mean square, and the energy of that field. The mean MRS kurtosis rose only from $4.722$ to $4.754$, which closes about $1.2\%$ of the gap to the sampled $7.448$.

The weak-field expansion in Section~\ref{sec:differ} does not explain the gap on its own either. Field 6 shows this. Its unit-variance spectrum at $N=128$ had third moment $0.0036$, the smallest absolute value in the sample, so the cubic terms that separate the two theories are small. Yet its whole-flow error was $32.2\%$ for MRS and $3.9\%$ for matrix entropy. A small third moment puts no comparable restriction on the higher orders.

\paragraph{Using samples to find maxima.} In field 11 at $N=256$, restarting the search from the sampled flows found the highest of four local maxima. Even the original forecast was much closer than MRS, with whole-flow errors of $4.67\%$ and $33.26\%$.

\paragraph{How many harmonics are enough?} The answer depends on what one wants to predict. The changes through degree 16 were small even in cases where degrees 29 through 32 alone exceeded the full-field tolerance. Resolving fine vorticity structure therefore requires a separate refinement check. For competing states, one must also check the entropy difference and the fluctuation terms. In field 15, at $N=96$, refinement changed the predicted share by $1.4$ percentage points, well below the standard error of $5.1$ points in the sampled share. In field 11, the cutoff moved the second change of entropy leader by two matrix dimensions.

\paragraph{Slow sampling.} At large $N$ a chain can stay in one state for a very long time. Parallel tempering \cite{hukushima} offers one way to sample bimodal distributions. Exchanges with auxiliary chains that move more readily between modes can improve exploration \cite[Section~5.1]{chok}. Since the energy is fixed here, a Boltzmann factor in the energy alone would be constant, so the auxiliary distributions would have to be chosen differently. A useful test of any such choice is whether chains started in opposite states agree on how much time they spend in each.

\paragraph{Open questions.} Theorem~\ref{thm:concentration} describes the exact equilibrium as $N$ tends to infinity. A natural next question is whether the matrix and MRS maximizers still differ in that limit at the tested energies. Another is how many of the branches in field 11 persist.

\clearpage
\flushbottom
\appendix
\section{Proof of the concentration theorem}\label{app:concentration}

The theorem conditions on an exact energy, and this is the main difficulty. A large-deviation estimate for a fixed energy window leaves open what happens when the window shrinks at fixed $N$. The proof closes this gap in five steps.
\begin{enumerate}
\item Lemma~\ref{lem:grid} finds a basis in which diagonal entries capture the large scales.
\item Lemma~\ref{lem:orbital} computes the cost of a macroscopic field under Haar measure, before conditioning.
\item We show that this cost is finite for some field at every energy with $0<E<E_*$.
\item Lemma~\ref{lem:smallball} bounds the contribution from points where the four constraint gradients are nearly dependent. On the remaining part of the group, Lemma~\ref{lem:transport} compares neighboring constraint surfaces by a change of variables.
\item Combining these estimates gives the same exponential cost on the exact surface, up to normalization, and hence the theorem.
\end{enumerate}

Throughout the proof $n=N^2$, $W=U\Lambda_N U^*$ and $w_N=T_N^{-1}W$. Probabilities without a subscript refer to normalized Haar measure $dU$. Write $(h,w)=\int hw\,dx$ and $v=\int\lambda^2\,d\nu(\lambda)>0$. All fields $w_N$ belong to the weakly compact ball $\mathcal B=\{w\in L^2_0:\|w\|_2\le M\}$. For an orthonormal basis $(e_j)_{j\ge1}$ of real harmonics of positive degree, the metric
\[
 d(w,z)=\sum_{j\ge1}2^{-j}|(e_j,w-z)|
\]
induces the weak topology on $\mathcal B$ and satisfies $d(w,z)\le\|w-z\|_2$. Since $K$ is compact, $F_\infty=(H,L)$ is continuous on this weak ball.

\subsection{A common basis for the large scales}

The diagonal of a Haar conjugate has a known large-deviation principle. To use it we need one basis, independent of the test field, in which the diagonal captures every fixed harmonic in the limit.

\begin{lemma}\label{lem:grid}
There are partitions of the sphere into $N$ cells of equal area with maximal diameter tending to zero, and a basis in each matrix dimension, with the following property. If $D_N(h)$ is diagonal in this basis with the cell averages of $h$ as entries, then for each fixed smooth $h$,
\[
 \sup_N\|T_N(h)\|_{\rm op}<\infty,\qquad
 \|T_N(h)-D_N(h)\|_2\longrightarrow0 .
\]
In particular the empirical eigenvalue distribution of $T_N(h)$ converges to $\mu_h$.
\end{lemma}

\begin{proof}
For a real orthonormal basis $Y_{\ell j}$ of $\mathcal H_\ell$, put $T_{\ell j}=T_N(Y_{\ell j})$ when $\ell<N$. The matrix $\sum_jT_{\ell j}^2$ commutes with the spin representation by rotation equivariance. Irreducibility and the normalized trace give $\sum_jT_{\ell j}^2=(2\ell+1)I$. Applying Cauchy--Schwarz to the vectors $T_{\ell j}u$ for a unit vector $u$ gives
\begin{equation}
 \|T_N(h)\|_{\rm op}\le\sum_{\ell<N}\sqrt{2\ell+1}\,\|P_\ell h\|_2,
 \qquad \|K_N A\|_{\rm op}\le\|A\|_2 .
 \label{eq:addition}
\end{equation}
The first sum is uniformly bounded for smooth $h$. For the second inequality apply the first to $K_N A$ in harmonic coordinates and use
\[
 \sum_{\ell=1}^{N-1}\frac{2\ell+1}{\ell^2(\ell+1)^2}
 =\sum_{\ell=1}^{N-1}\left(\frac1{\ell^2}-\frac1{(\ell+1)^2}\right)=1-N^{-2}.
\]
The scalar addition theorem gives $\sum_jY_{\ell j}(x)^2=2\ell+1$, so the same argument yields $\|Kh\|_\infty\le\|h\|_2$.

Order the spin basis by decreasing eigenvalue of $X_3$ and divide it into consecutive blocks of lengths $b$ between $\lfloor\sqrt N\rfloor$ and $2\lfloor\sqrt N\rfloor$. Assign them successive latitude bands of height $2b/N$ in $z=x_3$, starting at the north pole. On a block with band midpoint $z_b$, replace $\widehat x_3$ by $z_b I$ and $\widehat x_1+i\widehat x_2$ by $\sqrt{1-z_b^2}$ times the cyclic upper shift. The nonzero superdiagonal entries before replacement are $2\sqrt{j(N-j)}/\sqrt{N^2-1}$ for $1\le j<N$. Uniform continuity of $\sqrt{1-z^2}$ gives an $o(1)$ change within each block. The $O(\sqrt N)$ entries removed or inserted at the block boundaries are bounded and hence contribute $o(1)$ in $\|\cdot\|_2$.

The three resulting Hermitian coordinate matrices commute. The Fourier basis on each block diagonalizes them at $b$ equally spaced longitudes. Take those longitudes as centers of equal sectors in the corresponding band. These cells have normalized area $1/N$ and shrink uniformly, including at the poles. Since the original and replacement matrices have bounded operator norms, telescoping a product shows that every fixed polynomial in the coordinates retains the $o(1)$ approximation in $\|\cdot\|_2$. In particular the symmetrized harmonic polynomial differs by $o(1)$ from the diagonal matrix of its grid values. Its normalized matrix norm tends to the $L^2$ norm of the harmonic, so the positive normalization in $T_N$ tends to one. Replacing grid values by cell averages also costs $o(1)$. Both $T_N$ and $D_N$ are contractions from $L^2$ into the normalized matrix norm, so approximation by finite harmonic sums finishes the norm estimate. The eigenvalue assertion follows from the Hoffman--Wielandt inequality.
\end{proof}

\subsection{The probability of a macroscopic field}

We next show that the limiting pressure exists and that its convex conjugate $I_{\rm mat}$ gives the exponential cost of a macroscopic field.

The spherical-integral limit of Guionnet and Zeitouni \cite{gz,gzadd}, in the form of \cite[Corollary~2.8]{bgh}, applies when the empirical laws converge in first Wasserstein distance and one of the spectra stays in a fixed compact interval. We write $W_1$ for this distance, equal on the line to the $L^1$ distance between increasing quantiles. The uniform spectral bounds and Lemma~\ref{lem:grid} verify the hypotheses for every smooth $h$. Thus \eqref{eq:pressure} converges to $G_{\rm mat}(h)=\mathcal G(\mu_h,\nu)$. We use twice the limiting log integral in \cite[Eq.~(1.3)]{bgh}, since the unitary case there has $\beta=2$ and the logarithm is divided by $\beta N^2$.

In the integral, changing the ordered test eigenvalues while keeping $\|\Lambda_N\|_{\rm op}\le M$ changes the normalized logarithm by at most $M$ times the average absolute eigenvalue change. This follows by using the same Haar matrix for the two diagonal test matrices. Hence $\mathcal G(\cdot,\nu)$ is $M$-Lipschitz in $W_1$. Moreover,
\[
 G_N(h)=n^{-1}\log\mathbb E\exp\{n(h,w_N)\},\qquad
 |G_N(h)-G_N(g)|\le M\|h-g\|_2 .
\]
Since $W_1(\mu_h,\mu_g)\le\|h-g\|_2$, the pressure limit extends to all $h\in L^2$. Adding a constant to a test leaves both pressures unchanged because the spectra are centered.

\begin{lemma}\label{lem:orbital}
For every relatively closed $C$ and relatively open $O$ in $\mathcal B$,
\begin{align*}
 \limsup_{N\to\infty}n^{-1}\log\Pr(w_N\in C)&\le-\inf_C I_{\rm mat},\\
 \liminf_{N\to\infty}n^{-1}\log\Pr(w_N\in O)&\ge-\inf_O I_{\rm mat}.
\end{align*}
\end{lemma}

\begin{proof}
Take $b<\inf_C I_{\rm mat}$. For each $w\in C$, a test $h$ in \eqref{eq:rate} gives $(h,w)-G_{\rm mat}(h)>b$. This inequality persists on a weak neighborhood of $w$. The exponential Markov inequality bounds the probability of this neighborhood by $\exp\{-nb+o(n)\}$. A finite subcover and then $b\uparrow\inf_C I_{\rm mat}$ give the upper bound.

For the lower bound let $d_N$ be the function equal on each cell to the associated diagonal entry of $W$ in the basis of Lemma~\ref{lem:grid}. We have $|d_N|\le M$ and for every smooth test
\[
 |(h,w_N-d_N)|\le M\|T_N(h)-D_N(h)\|_2=o(1).
\]
Applying this to a finite initial segment of the basis defining $d$ and bounding the tail gives $\sup_U d(w_N,d_N)\to0$.

By the diagonal large-deviation theorem of Belinschi, Guionnet and Huang \cite[Theorem~1.1]{bgh}, the law of the empirical measure $\mu_{d_N}$ obeys a large-deviation principle on probability measures on $[-M,M]$. At speed $n$ the rate is
\[
 J(\gamma)=\sup_\alpha
 \left\{\int_0^1 Q_\alpha(t)Q_\gamma(t)\,dt-\mathcal G(\alpha,\nu)\right\}.
\]
Here the change from speed $2n$ in \cite{bgh} multiplies their rate by two. The theorem permits repeated eigenvalues. On the common compact interval the weak topology is the $W_1$ topology. The supremum over test laws of finite first moment can be restricted to bounded laws by truncation, using the $W_1$ bound on $\mathcal G$.

Fix $w\in O$ of finite rate. The bound $G_{\rm mat}(h)\le M\int |h|\,dx$ follows by comparing the spherical integral with its largest integrand. Applying \eqref{eq:rate} to multiples of bounded tests, with constants allowed, shows that $|w|\le M$ almost everywhere. For a fixed test law $\alpha$, the largest possible pairing with $w$ is the increasing quantile pairing. To attain it, choose a uniform variable $t$ on the sphere with $w=Q_{\mu_w}(t)$, assigning uniform ranks within each positive-area level set using nonatomicity. Then $h=Q_\alpha(t)$ realizes the pairing. Bounded tests suffice in \eqref{eq:rate} by $L^2$ continuity, so $J(\mu_w)=I_{\rm mat}(w)$.

Let $\bar w_N$ be the cell averages of $w$. They tend to $w$ in $L^1$ by continuous approximation. On $\{W_1(\mu_{d_N},\mu_w)<\epsilon\}$, sorting the diagonal entries against these averages gives a permutation $\sigma$ of the cells with
\[
 \|d_N^\sigma-w\|_1
 \le W_1(\mu_{d_N},\mu_{\bar w_N})+\|\bar w_N-w\|_1
 \le\epsilon+2\|\bar w_N-w\|_1 .
\]
The squared $L^2$ error is at most $2M$ times this bound. For small fixed $\epsilon$ and large $N$ some permutation therefore places $d_N$ in a fixed $d$-ball about $w$ whose closure lies in $O$. Exchangeability of the diagonal entries and a union bound over permutations give
\[
 \Pr(w_N\in O)\ge\frac1{N!}\Pr\{W_1(\mu_{d_N},\mu_w)<\epsilon\},
\]
using the uniform approximation by the diagonal. The diagonal lower bound and $\log(N!)=o(n)$ give an exponent at least $-I_{\rm mat}(w)$. Taking the supremum over $w$ proves the result.
\end{proof}

\subsection{Finite cost at interior energies}

Conditioning makes sense only if some field at the prescribed energy has finite cost. We bound the cost by restricting the orbit integral to matrices close to the best alignment with the test field.

The ordered matrix trace inequality and Lemma~\ref{lem:grid} give $G_{\rm mat}(h)\le B_\nu(h)$, first for smooth $h$ and then by continuity. The quantity $B_\nu(h)$ is the largest pairing over couplings of $dx$ and $\nu$, so $0\le B_\nu(h)\le\sqrt v\|h\|_2$. By scaling tests, all fields of finite rate belong to $\mathcal D_\nu$. This intersection of weakly closed half-spaces lies in the ball of radius $\sqrt v$ and is therefore weakly compact. Since $P_1w=0$ implies $H(w)\le\|w\|_2^2/12$, the maximum $E_*$ exists and is at most $v/12$.

For a centered test $h$, the coupling with density
\[
 1+\frac{\lambda}{2M}\left(\operatorname{sign}h(x)-\int\operatorname{sign}h\,dx\right)
\]
relative to $dx\,d\nu$ has the prescribed marginals and is nonnegative. Thus $B_\nu(h)\ge v\|h\|_1/(2M)$. Every centered $w$ with $\|w\|_\infty\le v/(2M)$ belongs to $\mathcal D_\nu$. Taking a small nonzero degree-two harmonic proves $E_*>0$.

We next show that $I_{\rm mat}(\alpha w)<\infty$ for $w\in\mathcal D_\nu$ and $0\le\alpha<1$. For smooth $h$, align the ordered eigenvalues of $\Lambda_N$ with those of $T_N(h)$ and denote the resulting conjugate by $W_0$. Then $\tau_N(T_N(h)W_0)\to B_\nu(h)$. Condition a Haar unitary $R$ on $\|R-I\|_{\rm op}\le\epsilon$. This ball has probability at least $(1+2/\epsilon)^{-2n}$. Indeed, a maximal $\epsilon$-separated subset of the group covers it by translates of the ball. The disjoint open ambient balls of radius $\epsilon/2$ about these centers fit inside the ball of radius $1+\epsilon/2$ in real dimension $2n$.

The conditional averaging map $A\mapsto\mathbb E[RAR^*]$ commutes with conjugation. On traceless Hermitian matrices it acts by a scalar $a_N$, as is seen first on diagonal matrices by phase and permutation invariance and then by diagonalization. Since $\|RW_0R^*-W_0\|_2\le2\epsilon\|W_0\|_2$, averaging the squared distance gives $a_N\ge1-2\epsilon^2$ for large $N$. Restricting \eqref{eq:pressure} to this ball about the alignment and applying Jensen's inequality yields
\[
 G_{\rm mat}(h)\ge (1-2\epsilon^2)B_\nu(h)-2\log(1+2/\epsilon).
\]
The inequality extends to $L^2$ by continuity. Choose $1-2\epsilon^2\ge\alpha$ and use \eqref{eq:rate} to obtain the claimed finite bound. Scaling a maximizer at $E_*$ by $\sqrt{E/E_*}$ now gives a finite-cost member of $\mathcal C_E$. Weak lower semicontinuity of \eqref{eq:rate} and weak compactness on $\mathcal B$ give
\begin{equation}
 b_E=\min_{w\in\mathcal C_E} I_{\rm mat}(w)<\infty,\qquad 0<E<E_* .
 \label{eq:finitecost}
\end{equation}

\subsection{A bound near dependent constraint gradients}

The density on a constraint surface can blow up where the four constraint gradients become dependent. We show that such points are too rare to matter.

Write $F=F_N$ and $y=(E,0)$ with $E>0$. Equip $U(N)$ with the bi-invariant metric in which $iD U$ has length $\|D\|_2$ for Hermitian $D$. In this frame the gradient of $a\cdot F$ for $a=(a_0,a')\in\mathbb R^4$ and the least singular value of $DF$ are
\begin{equation}
 B_a=a_0K_N W+a'\cdot\widehat x,\qquad
 G_a=i[W,B_a],\qquad s=\min_{|a|=1}\|G_a\|_2 .
 \label{eq:constraintgrad}
\end{equation}
Indeed, the variation of $W$ is $i[D,W]$, so the derivative of $a\cdot F$ is $\tau_N(DG_a)$. In what follows $c,C$ denote positive constants independent of large $N$ that may change from line to line.

\begin{lemma}\label{lem:smallball}
There are a neighborhood of $y$ and a number $\rho_0>0$ such that for every center $y'$ in this neighborhood and $0<\rho<\rho_0$,
\begin{equation}
 \Pr\{|F-y'|\le\rho,\ s\le\rho\}\le C^n\rho^{cn-4}.
 \label{eq:smallball}
\end{equation}
\end{lemma}

\begin{proof}
The key estimate is that $G_a$ has a large derivative in aggregate even where its value is small. Write $\mathrm{ad}_A D=[A,D]$, and use $\|\cdot\|_{\rm HS}$ for the Hilbert--Schmidt norm of a linear map between inner product spaces with the normalized metric on matrices. For $|a|=1$, differentiating the frame coefficients in \eqref{eq:constraintgrad} gives
\[
 DG_a=-\mathrm{ad}_{B_a}\mathrm{ad}_W+a_0\mathrm{ad}_W K_N\mathrm{ad}_W .
\]
The second term has bounded Hilbert--Schmidt norm since $\|K_N\|_{\rm HS}^2=1-N^{-2}$ and $\|\mathrm{ad}_W\|\le2M$. For traceless Hermitian $B,W$ we have
\begin{equation}
 \|\mathrm{ad}_B\mathrm{ad}_W\|_{\rm HS}^2
 =2N\operatorname{Tr}(B^2W^2)+2\operatorname{Tr}(B^2)\operatorname{Tr}(W^2)+4(\operatorname{Tr}BW)^2 .
 \label{eq:super}
\end{equation}
To check this, complexify the Hermitian space and expand the trace of $\mathrm{ad}_B^2\mathrm{ad}_W^2$ using $\operatorname{Tr}_{\rm maps}(D\mapsto A D C)=\operatorname{Tr}(A)\operatorname{Tr}(C)$. The first term on the right is nonnegative since $\operatorname{Tr}(B^2W^2)=\operatorname{Tr}((BW)^*BW)$.

Writing $(H,L)=F(U)$, the degree-one eigenvalue of $K_N$ gives
\[
 \|B_a\|_2^2=a_0^2\|K_NW\|_2^2+a_0 a'\cdot L+|a'|^2/3,
 \qquad \|K_NW\|_2\ge 2H/\|W\|_2 .
\]
Near $y$ both $\|B_a\|_2$ and $\|W\|_2$ are bounded below uniformly over unit $a$, since $H$ stays positive, $\|W\|_2\le M$ and $\|W\|_2^2\to v$. Thus the middle term of \eqref{eq:super} gives $\|DG_a\|_{\rm HS}^2\ge c_0 n$ for large $N$ after allowing for the bounded second term of $DG_a$. On the whole group, \eqref{eq:addition} bounds $\|B_a\|_{\rm op}$. The commutator bound therefore gives uniform operator norm bounds on $DG_a$ and $DF$. In particular $DF$ in the invariant frame and $s$ are uniformly Lipschitz in geodesic distance.

Let $\mathcal L$ be the group Laplacian with nonpositive spectrum. In an orthonormal Hermitian basis $D_j$, completeness gives $\sum_jD_j A D_j=n\tau_N(A)I$. Summing the second derivatives in the corresponding invariant frame yields
\[
 \mathcal L W=-\sum_j[D_j,[D_j,W]]=-2nW .
\]
For $W_j=i[D_j,W]$ we have $\sum_j\|W_j\|_2^2\le4M^2 n$. The cross term in $\mathcal L G_a$ is $2ia_0\sum_j[W_j,K_N W_j]$, of norm at most $4\sum_j\|W_j\|_2^2$ by \eqref{eq:addition}. The cross term in $\mathcal L H$ is $\sum_j\tau_N(W_jK_N W_j)$, also $O(n)$. The remaining terms use $\mathcal L W$ directly, giving $\|\mathcal L G_a\|_2+|\mathcal L F|\le Cn$.

Fix a unit $a$ and set $f=\|G_a\|_2^2+|F-y'|^2$. The first derivative bounds give $|\nabla f|^2\le Cf$. The product rule gives
\[
 \mathcal L f=2\|DG_a\|_{\rm HS}^2+2\|DF\|_{\rm HS}^2+O(n\sqrt f).
\]
Thus $|\mathcal L f|\le Cn$ everywhere. By choosing the neighborhood of $y$ and then $\delta>0$ sufficiently small, we have $\mathcal L f\ge c_1 n$ whenever $f<\delta$.

For $\epsilon>0$ and $p=c_2n$, integrate the divergence of $(f+\epsilon)^{-p}\nabla f$ over the group to obtain
\[
 0=\mathbb E\left[(f+\epsilon)^{-p}
 \left(\mathcal L f-\frac{p|\nabla f|^2}{f+\epsilon}\right)\right].
\]
Choose $c_2>0$ small enough that the bracket is at least $c_1n/2$ on $f<\delta$. It is bounded below by $-Cn$ elsewhere. Splitting the integral gives $\mathbb E(f+\epsilon)^{-p}\le C\delta^{-p}$, which also holds at $\epsilon=0$ by monotone convergence. Hence $\Pr(f\le C'\rho^2)\le C^n\rho^{2p}$ for fixed $C'$. A $\rho$-net of the unit sphere in $\mathbb R^4$ needs at most $C\rho^{-4}$ points. Since $G_a$ is uniformly Lipschitz in $a$, the event in \eqref{eq:smallball} implies $f\le C'\rho^2$ for some point of this net. The union bound proves the lemma.
\end{proof}

\subsection{Comparison of neighboring constraint surfaces}

On the regular part $s>0$ of the level $F^{-1}(y')$ define
\begin{equation}
 d\sigma_{N,y'}=
 \frac{d\mathcal H^{n-4}}{\operatorname{vol}(U(N))\sqrt{\det(DF\,DF^*)}},
 \label{eq:coarea}
\end{equation}
where the group metric defines both volume and Hausdorff measure. The coarea formula disintegrates Haar measure on the regular set as $d\sigma_{N,y'}\,dy'$. To condition at a specified level, we need control at every nearby $y'$, including possible critical values. The next lemma provides it by moving mass between neighboring levels.

\begin{lemma}\label{lem:transport}
In a smaller neighborhood of $y$, uniformly for $y'$ there, all sufficiently large $N$ and small $\rho>0$,
\begin{equation}
 \sigma_{N,y'}\{0<s<\rho\}\le C^n\rho^{cn-12}.
 \label{eq:bad}
\end{equation}
For every continuous $g$ on the group, $y'\mapsto\sigma_{N,y'}(g)$ is continuous there and is the density of $F_\#(g\,dU)$.
\end{lemma}

\begin{proof}
On $s>0$ put $D=DF$ in the invariant frame and $D^+=D^*(DD^*)^{-1}$. For a fixed unit vector $a\in\mathbb R^4$ the vector field with coefficients $X=D^+a$ moves $F$ at velocity $a$. Its length is at most $1/s$. Differentiation gives
\[
 dD^+=-D^+(dD)D^++(I-D^+D)(dD)^*(D^+)^*D^+ .
\]
The uniform bound on $dD$ gives $\|dX\|\le C/s^2$ for the derivative of the frame coefficients. Each invariant frame vector has zero divergence, so $|\operatorname{div} X|\le Cn/s^2$.

Let $\Phi_t$ denote this flow. If $s(U)\ge\rho$, then $s(\Phi_t U)\ge\rho/2$ for $0\le t\le c_3\rho^2$ with $c_3>0$ sufficiently small. Indeed, up to a first crossing of $\rho/2$ the distance traveled is at most $2t/\rho$, and the Lipschitz bound on $s$ precludes such a crossing in this time. Integration of the divergence bounds the absolute log volume Jacobian by $Cnt/\rho^2$. The same Jacobian applies to the measure in \eqref{eq:coarea} under transport from $y'$ to $y'+ta$. In submersion coordinates the base map is a translation, so the full derivative is block triangular with identity on the base. Factoring the Haar volume in these coordinates gives precisely the weighted Jacobian on the level.

Transport $\{\rho\le s<2\rho\}$ on the level $y'$ to each $y'+u$ with $0<|u|<c_3\rho^2$, using $a=u/|u|$ and $t=|u|$. By the same distance bound the images have $s\le3\rho$ after decreasing $c_3$ if necessary. Each transport is injective and reduces the measure by at most a factor $e^{Cn}$. Integrating over the four-dimensional ball of levels gives
\[
 \sigma_{N,y'}\{\rho\le s<2\rho\}
 \le C\rho^{-8}e^{Cn}\Pr\{|F-y'|\le c_3\rho^2,\ s\le3\rho\}
 \le C_1^n\rho^{cn-12}
\]
by \eqref{eq:smallball}. Summing over dyadic scales proves \eqref{eq:bad} for large $N$.

Covering a compact neighborhood of $y$ by $O(\rho^{-4})$ balls in \eqref{eq:smallball} and sending $\rho$ to zero shows that the critical set above this neighborhood has zero Haar measure for large $N$. With a continuous cutoff vanishing near $s=0$, the integral of $g$ over a level is continuous in the level by a finite partition of unity in submersion charts. The bound \eqref{eq:bad} allows removal of the cutoff by uniform convergence at each sufficiently large $N$. The coarea formula now gives the stated density.
\end{proof}

\subsection{Conditioning at the prescribed energy}

We can now transfer the cost under Haar measure to the exact constraint surface.

\begin{proof}[Proof of Theorem~\ref{thm:concentration}]
Let $y_N=(E_N,0)$ and write $m_N$ for the image of $\sigma_{N,y_N}$ under $U\mapsto w_N$. We bound this unnormalized measure before dividing by its mass. The map to $w_N$ is $2M$-Lipschitz into $L^2$ by the commutator bound and the harmonic isometry.

For a relatively closed $C\subset\mathcal B$, write $C^r$ for its closed $d$-neighborhood of radius $r$. Fix small $\rho>0$ and $0<\epsilon<c_3\rho^2$. Transport the part over $C$ with $s\ge\rho$ to each level within $\epsilon$ of $y_N$. The change in $d$ is at most $4M\epsilon/\rho$ and the absolute log Jacobian is at most $C_2 n\epsilon/\rho^2$. For large $N$ we have $|y_N-y|<\epsilon$. Integrating over levels as above and using \eqref{eq:bad} for the part with $s<\rho$ gives
\begin{align*}
 m_N(C)&\le C_1^n\rho^{cn-12}\\
 &\quad+C_2\epsilon^{-4}e^{C_2 n\epsilon/\rho^2}
 \Pr\{w_N\in C^{4M\epsilon/\rho},\ |F_\infty(w_N)-y|\le2\epsilon\}.
\end{align*}
Apply Lemma~\ref{lem:orbital} and let $\epsilon\downarrow0$ at fixed $\rho$. Compactness and lower semicontinuity imply that the infima of $I_{\rm mat}$ over the nested closed sets tend to the infimum over $C\cap\mathcal C_E$. The first term has upper exponential rate at most $\log C_1+c\log\rho$, which tends to $-\infty$ as $\rho\downarrow0$. Consequently
\[
 \limsup_{N\to\infty}n^{-1}\log m_N(C)\le-\inf_{C\cap\mathcal C_E}I_{\rm mat}.
\]

For a relatively open $O\subset\mathcal B$, take $w\in O\cap\mathcal C_E$ of finite rate. Choose $\rho$ so small that the upper exponential rate in \eqref{eq:smallball} is less than $-I_{\rm mat}(w)-1$. Choose a $d$-ball $V$ about $w$ with closure in $O$. For any sufficiently small fixed $\epsilon>0$, Lemma~\ref{lem:orbital} gives the open event
\[
 w_N\in V,\qquad |F_\infty(w_N)-y|<\epsilon/2
\]
a lower exponential rate of at least $-I_{\rm mat}(w)$. Removing $s<\rho$ preserves this lower bound by \eqref{eq:smallball} when $\epsilon<\rho$. For large $N$ the remaining points lie on levels at distance at most $\epsilon$ from $y_N$. Transport each such level to $y_N$. The displacement estimate keeps the images over $O$ if $\epsilon$ is small enough. The Jacobian bound and integration over the original levels therefore bound the remaining Haar probability from above by $C\epsilon^4 e^{Cn\epsilon/\rho^2}m_N(O)$. Taking the lower exponential rate, sending $\epsilon$ to zero and optimizing over $w$ gives
\[
 \liminf_{N\to\infty}n^{-1}\log m_N(O)\ge-\inf_{O\cap\mathcal C_E}I_{\rm mat}.
\]

Using the whole ball in both inequalities and applying \eqref{eq:finitecost}, we obtain $n^{-1}\log m_N(\mathcal B)\to-b_E>-\infty$. In particular the mass is positive for all sufficiently large $N$. By Lemma~\ref{lem:transport}, the conditional average of any continuous $g$ over $|F-y_N|<\epsilon$ tends as $\epsilon\downarrow0$ at that fixed $N$ to $\sigma_{N,y_N}(g)/\sigma_{N,y_N}(1)$. This identifies \eqref{eq:micro} even at a critical value.

Dividing $m_N$ by its mass subtracts $b_E$ from the rate on $\mathcal C_E$, with infinite rate off that set. On the weakly closed complement of any open neighborhood of $\mathcal M_{\rm mat}(E)$ the resulting rate has strictly positive infimum by compactness. The upper bound proves exponential concentration.
\end{proof}

\section{Weak-field comparison of the pressures}
\label{app:expansion}

Section~\ref{sec:differ} compared the two pressures through third order. Here we derive those expansions and extend them by one order. For a bounded test field $h$ with zero mean the fourth-order terms are
\begin{align}
 G_{\rm mat}(h)&=\frac v2s_2+\frac{m_3}{3}s_3+
 \frac{(m_4-2v^2)s_4+(3v^2-2m_4)s_2^2}{4}
 +O(\|h\|_\infty^5),\label{eq:hc4}\\
 G_{\rm MRS}(h)&=\frac v2s_2+\frac{m_3}{6}s_3+
 \frac{(m_4-3v^2)s_4-3(m_4-v^2)s_2^2}{24}
 +O(\|h\|_\infty^5).\label{eq:mr4}
\end{align}
Here $s_j=\langle h^j\rangle$ and $m_j$ is the $j$th moment of $\nu$. We give details since replacing the ordinary cumulants by free cumulants would miss part of the comparison. We treat the matrix pressure first, then MRS, and end with what the comparison implies.

For the matrix integral we use the convergent small-coupling expansion of Collins, Guionnet, and Maurel-Segala \cite[Theorem~0.1]{cgms}. We may compute the limiting pressure with independently diagonalized inputs, approximating each law by the successive means of its quantile function on $N$ equal intervals. This preserves centering. The joint moments of these diagonal approximations converge by bounded convergence. Scaling the two inputs to operator norm at most one gives a uniform small-coupling range. For traceless inputs $A,B$ with normalized moments $a_j,b_j$, set $Y=\operatorname{Tr}(AUBU^*)$. The coefficient of $t^k$ in $N^{-2}\log\mathbb E e^{NtY}$ is $N^{k-2}\operatorname{cum}_k(Y)/k!$. The unitary integration formula \cite{cs} gives
\[
 \mathbb E Y^k=\sum_{\sigma,\pi\in S_k}
 \mathrm{Wg}_N(\sigma^{-1}\pi)
 \prod_{c\in\sigma}\operatorname{Tr} A^{|c|}
 \prod_{c\in\pi}\operatorname{Tr} B^{|c|},
\]
where the products run over cycles. Tracelessness eliminates fixed points. For $N\ge3$ this yields
\[
 \mathbb E Y^2=\frac{N^2a_2b_2}{N^2-1},\qquad
 \mathbb E Y^3=\frac{2N^3a_3b_3}{(N^2-1)(N^2-4)} .
\]
The second expression gives the factor $2/3!$ in \eqref{eq:hc4}.

For $k=4$ only four-cycles and pairs of transpositions survive. The Weingarten weights for the identity, a transposition, and a double transposition are $N^{-4}(1+6N^{-2}+O(N^{-4}))$, $-N^{-5}+O(N^{-7})$, and $N^{-6}+O(N^{-8})$, respectively. The equal pairs of four-cycles contribute six terms. Joining the cycles in one of the three pairings gives twelve mixed terms in each order. For two pairings there are three diagonal corrections of weight six and six off-diagonal terms of weight one. Subtracting three variance squares removes the leading term and six more units at order $N^{-2}$. Taking $a_j\to s_j$ and $b_j\to m_j$ gives
\[
 \lim_N N^2\operatorname{cum}_4(Y)=
 6s_4m_4-12(s_4v^2+s_2^2m_4)+18s_2^2v^2 .
\]
Division by $4!$ gives the quartic term.

For MRS, \eqref{eq:mrs} gives
\[
 G_{\rm MRS}(h)=\left\langle\log\int e^{\alpha(\lambda)+\lambda h}\,d\nu(\lambda)\right\rangle
 -\int\alpha(\lambda)\,d\nu(\lambda).
\]
Choose the gauge $\int\alpha\,d\nu=0$. The derivative of $\alpha\mapsto\langle p_h(\cdot,\lambda)\rangle-1$ at $(\alpha,h)=(0,0)$ is the identity on centered $L^\infty(\nu)$. The analytic implicit function theorem and expansion of the marginal constraint give $\alpha(\lambda)=-(\lambda^2-v)s_2/2+O(\|h\|_\infty^3)$. In addition to the ordinary scalar cumulants the fourth-order term contains
\[
 \tfrac12\int\alpha^2\,d\nu+\tfrac12s_2\int\lambda^2\alpha\,d\nu
 =-\tfrac18(m_4-v^2)s_2^2+O(\|h\|_\infty^5).
\]
This proves \eqref{eq:mr4}.

It remains to compare the quartic coefficients. For $m_3=0$ equality of the quartic coefficients of $s_4$ would require $m_4=9v^2/5$, while equality for $s_2^2$ would require $m_4=5v^2/3$. The two moment polynomials are linearly independent as $h$ varies. Thus the pressures differ for every bounded law with $v>0$, including a symmetric two-level law. A difference of pressures alone does not imply that constrained maximizers differ at a given energy.

\section{Interior energy of the random vortex fields}
\label{app:interior}

Theorem~\ref{thm:concentration} requires an energy strictly between zero and $E_*$. We show that $0<H(w_0)<E_*$ almost surely for \eqref{eq:vortices}. The lower bound holds as soon as $f\ne0$. For the upper bound, a rearrangement that raises energy while keeping $L=0$ suffices, because every rearrangement of $w_0$ is in $\mathcal D_\nu$. We first show that such a rearrangement exists when four fields are linearly independent, then check that they are independent almost surely.

Use the spherical Poisson bracket $\{p,q\}=x\cdot(\nabla p\times\nabla q)$. An area-preserving flow with stream function $\chi$ varies $f$ by $\{\chi,f\}$. Integration by parts shows that the derivatives of energy and angular momentum pair $\chi$ with $\{f,Kf\}$ and the three fields $\{f,x_i\}$. If these four fields are independent, take them as generators and compose their flows. The derivative with respect to the four flow times is the invertible Gram matrix. The inverse function theorem gives a nearby rearrangement with strictly larger energy at zero momentum. Normalization by $\|f\|_2$ preserves the strict comparison.

The three rotation derivatives are independent when the matrix of $P_2 f$ has distinct eigenvalues, since then no nonzero infinitesimal rotation fixes it. They have degrees at most 20. The bracket of harmonics of degrees $\ell,k$ has degree at most $\ell+k-1$, and self-brackets vanish. Hence
\[
 P_{38}\{f,Kf\}=\left(\frac{1}{19\cdot20}-\frac{1}{20\cdot21}\right)P_{38}\{P_{20}f,P_{19}f\}.
\]
The discriminant of the degree-two matrix and the squared norm of this projection are real analytic in the centers and strengths. Each therefore vanishes on a set of probability zero unless it vanishes identically, and one example rules that out. Put two centers on the first and second coordinate axes with distinct positive strengths and set the other strengths to zero. The kernel has positive Legendre coefficients by Rodrigues' formula and integration by parts against $e^{40t}$. The degree-two matrix is proportional to the traceless part of $\operatorname{diag}(g_1,g_2,0)$. The top homogeneous term of the bracket on the right is a nonzero multiple of $x_3x_1^{18}x_2^{18}(x_1-x_2)$. This product is not divisible by $x^\mathsf Tx$, so its top harmonic is nonzero. This proves the required independence and the strict energy bound.

\section{Additional numerical checks}
\label{app:checks}

This appendix collects details that support the main text. The first two subsections concern the solver. The next describes how we align flows. We then give the checks on the classification of states in fields 15 and 2, examine slow changes of state in fields 9 and 15 at $N=256$, and describe the numerical tests on the branches of field 11. The last two subsections cover the mixing diagnostics and the archived data.

\subsection{Step sizes in the derivative check}
\label{app:derivatives}

For the check in Section~\ref{sec:checks} we took a unit test field $h$ with degrees two and three and a fixed unit direction $f$ drawn by normalizing a Gaussian vector in $V_{20}$. With $\delta_t G=[G(h+tf)-G(h-tf)]/(2t)$, we compared $\delta_t G_N$ with $(w,f)$ and $\delta_t w$ with $Cf$, where $w=\nabla_{20}G_N(h)$. The errors quoted there are for $t=10^{-5}$. The Hessian error fell by roughly a factor of 100 as $t$ decreased from $10^{-3}$ to $10^{-4}$ at each size, as expected for a central difference. Reducing $t$ from $10^{-5}$ to $10^{-6}$ increased that error at the two smaller sizes.

\subsection{Refinement of individual solutions}
\label{app:refinement}

Table~\ref{tab:detail} gives the individual results for the first pair of competing matrix maxima. At degree 32 two additional starts per theory recovered both matrix solutions and the same MRS solution. Increasing the MRS quadrature from $64\times128$ to $96\times192$ at this size changed its kurtosis by less than $10^{-10}$.

\begin{table}[htbp]
\centering
\caption{Refinement for field 15 at $N=96$. The first three columns of values give the kurtosis of the smoothed solution. The remaining columns give relative changes in unsmoothed vorticity. The last column restricts the difference to the first 16 degrees and was added after the preliminary check.}
\label{tab:detail}
\small
\begin{tabular}{lrrrrrr}
\toprule
& \multicolumn{3}{c}{Kurtosis at cutoff $p$} & \multicolumn{2}{c}{Full field} & Degrees $1$--$16$\\
\cmidrule(lr){2-4}\cmidrule(lr){5-6}\cmidrule(l){7-7}
Solution & 20 & 28 & 32 & $20\to28$ & $28\to32$ & $28\to32$\\
\midrule
Matrix, lower peak & 7.4268 & 7.4268 & 7.4268 & $2.946\%$ & $0.923\%$ & $0.001\%$\\
Matrix, upper peak & 8.0048 & 8.0064 & 8.0064 & $5.326\%$ & $1.631\%$ & $0.004\%$\\
MRS & 5.2176 & 5.2176 & 5.2176 & $0.151\%$ & $0.026\%$ & $<0.001\%$\\
\bottomrule
\end{tabular}
\end{table}

Across the ten cases of Table~\ref{tab:cutoff}, the extra degree-32 searches used two starting patterns per theory and case, except for the matrix calculation at $N=256$, where we used continuation alone. These additional starts gave no new maxima. After the check on field 15, we restricted the planned extra searches at degrees 16 and 24 to failures in kurtosis, the retained degrees, the scaled entropy difference, or the log odds. The full-field tolerance and the count of failures in Table~\ref{tab:cutoff} were unchanged.

\subsection{Alignment, energy reference, and map orientation}
\label{app:align}

\paragraph{Alignment.} For the whole-flow error \eqref{eq:flow} we select indices $0,33,\ldots,990$ from the saved states of each chain, giving 31 per chain and 248 in all. We approximate the minimum in \eqref{eq:flow} by maximizing the inner product. Starting from a representative sampled state selected by low-degree overlap, we alternate alignment and averaging for up to 12 rounds, stopping when the relative change falls below $2\times10^{-4}$. For each parity we screen 6,000 rotations through degree eight, then refine the best candidates by Newton steps through degree 16. We keep two candidates per parity in the early iterations, four in the final sample alignment, and 30 for a prediction. The mean is updated once more after the final alignment. The search gives a numerical estimate of \eqref{eq:flow} and need not find the best orientation globally.

\paragraph{Convergence of the alignment.} After 12 alignment rounds, 55 smooth and 21 vortex cases exceeded the relative change tolerance of $0.0002$. The largest remaining change was below $0.0157$. We ran three more rounds in these 76 cases and realigned both predictions. Neither error changed by more than $0.114$ percentage points and no whole-flow winner changed. The tables retain the original 12-round cap.

\paragraph{Energy reference.} In \eqref{eq:tv} the comparison code used the same reference for both theories and the samples, namely the energy of the MRS prediction through degree 16. Its relative difference from $E$ is below $0.009\%$ in all 176 cases. Changing that denominator rescales both errors for a field by the same factor and preserves every paired decision.

\paragraph{Orientation of the maps.} For Figure~\ref{fig:maps} we use a separate, reproducible orientation determined by each field alone. Write $P_2u=x^\mathsf T A x$ with $A$ symmetric and traceless. Let $p,n$ be unit eigenvectors of its largest and smallest eigenvalues, oriented so that $u(p)\ge u(-p)$ and $u(n)\le u(-n)$. In the right-handed frame $((p+n)/\sqrt2,(n-p)/\sqrt2,p\times n)$ the two stronger ends lie on the equator at longitudes $-45^\circ$ and $45^\circ$. The displayed means use 8,000 saved states each. This view requires no fitted rotation against a reference and is distinct from the alignment used in \eqref{eq:flow}.

\subsection{An alternative observable for field 15}
\label{app:rare}

The two states of field 15 at $N=96$ can be told apart without using kurtosis. The degree-three energy share $e_3/E$ distinguishes them without forming a fourth moment. Its mean was $1.52\%$ in the low kurtosis class and $7.45\%$ in the high one. When we classified individual saved states by whether this share exceeded $4.42\%$, the high state accounted for $19.4\%$ of them, with a standard error of $5.2$ percentage points across chains. This agrees with the $19.4\%$ obtained from kurtosis windows. The two estimates use the same trajectories, so the agreement checks the classification.

\subsection{Conditional alignment for field 2}
\label{app:selection}

For Figure~\ref{fig:fieldtwo} we used every saved state with a complete 50-move window. For a window starting at move $i$ we assign its class to move $i+25$. This leaves 5,010 low and 2,950 high records. Within each class we concatenated the records in chain order and chronological order within each chain. We divided the resulting sequence into 240 equal intervals and took the middle record of each interval. We aligned the records of each class to their own mean over rotations and reflections, starting each search from the four principal-axis frames of either parity and iterating until the mean changed by less than $2\times10^{-5}$ in relative norm. For display we chose the frame from the quadrupole axes of the aligned sample mean and applied the same rotation to its fitted prediction.

Repeating the calculation with records one quarter and three quarters of the way through each interval gave matching errors between $2.30\%$ and $2.38\%$ for the lower class and between $1.64\%$ and $1.67\%$ for the higher class. These ranges measure sensitivity to thinning the same trajectories.

\subsection{Slow changes of state in fields 9 and 15 at \texorpdfstring{$N=256$}{N = 256}}
\label{app:continuation}

\begin{figure}[!htbp]
\centering
\includegraphics[width=\linewidth]{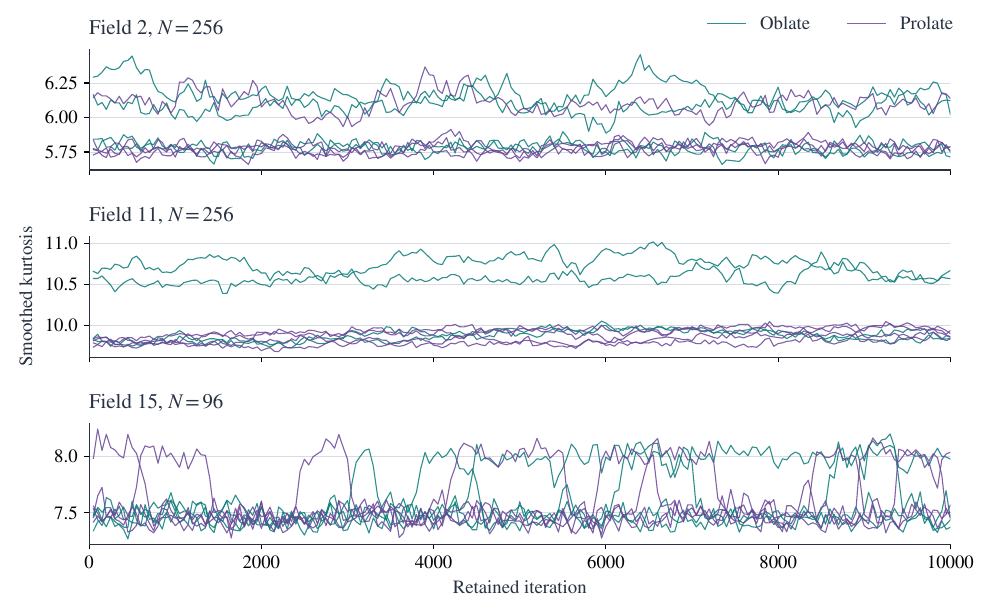}
\caption{Kurtosis after the common 5,000-move warmup. Each point averages 50 consecutive draws within a chain. The two kurtosis ranges in fields 2 and 11 at $N=256$ persist across the retained interval. Field 15 at $N=96$ shows repeated switches. Color indicates the starting quadrupole.}
\label{fig:continuation}
\end{figure}

The chains for field 15 at $N=256$ gave a mean kurtosis of $7.979$ against the forecast of $7.989$. Individual means ranged from $7.956$ to $7.993$. Even this narrow range gave $\widehat R=1.029$ and a bulk ESS of 195. Figure~\ref{fig:continuation} contrasts three cases in which the chains disagree more visibly.

Field 9 has a different difficulty. An additional search at $N=256$ found a second maximum and a nearby saddle (Table~\ref{tab:nine}). The scaled entropy of the second maximum is $3.57$ below the main one and only $0.0024$ above the saddle.

\begin{table}[htbp]
\centering
\caption{Stationary solutions found for field 9 at $N=256$. The vortex columns give the smoothed vorticity at the two positive vortices. The last column counts directions in which the entropy increases.}
\label{tab:nine}
\small
\begin{tabular}{lrrrr}
\toprule
Solution & Kurtosis & Stronger vortex & Weaker vortex & Rising directions\\
\midrule
Main maximum & 6.554 & 1.629 & 1.028 & 0\\
Second maximum & 6.438 & 1.401 & 1.335 & 0\\
Saddle & 6.436 & 1.368 & 1.368 & 1\\
\bottomrule
\end{tabular}
\end{table}

The two maxima differ mainly in the gap between the positive vortices, which is $0.60$ in the main maximum and $0.07$ in the second. In the eight chains the mean gap ranged from $0.437$ to $0.625$, with $\widehat R=1.121$. Field 9 remains in the comparison over 15 fields. Its forecast is the main maximum.

\subsection{Checking the solutions and branch endpoints for field 11}
\label{app:eleven}

Sections~\ref{sec:eleven} and~\ref{sec:branches} rest on solutions found from sampled flows and followed across matrix sizes. We describe how we started the searches, checked the solutions, compared their entropies, and located the ends of the branches.

\paragraph{From samples to initial guesses.} For each chain at $N=256$ we formed an aligned mean from 250 evenly spaced snapshots using only the samples to set the orientation. An offset set of 250 snapshots gave the same nearest solution for every chain. For Figure~\ref{fig:eleven} we aligned all 1,000 snapshots to the chain reference, then averaged each consecutive group of 100. For each solution at $p=20$ we rotated and reflected the block means against that solution, refining 16 candidates per parity. The norm of the block mean supplies the denominator in \eqref{eq:flow}. The kurtosis and degree-two energy share average all 1,000 retained moves in the corresponding block. To compare axis gaps we restricted both the solutions and the samples to degrees 1 through 16 and used heat smoothing at time $1/64$.

To initialize the searches we removed degree one from selected sample means and restored the target energy. We solved \eqref{eq:stationary} with the original spectrum. Different initial guesses sometimes converged to the same solution. A separate stationary point with kurtosis $9.832$ had one positive transverse eigenvalue, about $0.0150$, so we excluded it from the maxima.

\paragraph{Evaluation and curvature.} To reduce the precision needed during the search, we scaled the exponential matrix $D$ of Section~\ref{sec:pressure} on both sides. Replacing $D$ by $RDT$ for positive diagonal $R,T$ conjugates $B$ by $R$. Thus $B_{ii}$ and $B_{ij}B_{ji}$ are unchanged. We computed the diagonal derivatives of $g$ by setting each row sum of its Jacobian to zero, since a common shift of all $y_i$ leaves $g$ unchanged. We subtracted the log determinants of the two scaling matrices when recovering $\log\det D$.

We checked all four solutions at both cutoffs at $N=256$ with the original unscaled evaluator. The largest absolute residual in $P_{2:p}(h-bKw)$ was below $5\times10^{-9}$. For the curvature check we projected $bK-C^{-1}$ onto the orthogonal complement of the three degree-one directions, the energy normal $Kw$, and the three rotation directions. This leaves 433 directions at $p=20$. The largest eigenvalues for A through D were $-0.0127$, $-0.0199$, $-0.0265$, and $-0.0218$. All remained negative at $p=32$. The outer linear algebra used double precision.

\paragraph{Continuation and entropy.} We rebuilt the matrix for the same spherical field at each $N$ and transferred the conjugate field $h$ and multiplier $b$ in the common harmonic basis. A bordered Newton system fixed the three rotation directions during correction. A large step in $N$ could converge to a different branch. For example, extending B directly from 224 to 192 returned A. We checked branch assignments by aligned distances and curvature. Branch X agrees with the archived solutions at $N=96$ and $128$ to within $3\times10^{-8}$ in relative root mean square after alignment.

For Figure~\ref{fig:entropy} we evaluated 111 stationary solutions at $p=20$. To remove the first-order effect of the small constraint residuals, we used
\[
 N^2\left[G_N(h)-(h,w)+b\{H(w)-E\}+(P_1h,P_1w)\right].
\]
The last two terms vanish at an exact solution of \eqref{eq:stationary}. The higher-cutoff checks near the crossings covered $N=170$ through $173$ and $227$ through $230$. We also recomputed the four solutions at $256$ and checked the branch endpoints separately.

\paragraph{Local endpoint test.} Failure of Newton iteration alone gives little evidence that a maximum has disappeared. At a nearby maximum $w_{\rm ref}$ let $u$ be a unit eigenvector of the largest transverse eigenvalue. We imposed $(u,w-w_{\rm ref})=t$ and fixed the three rotation coordinates. The additional multiplier $f(t)$ in the $u$ direction vanishes at a stationary solution of the original equations. Differentiating the bordered equations gives $f'(t)$, whose zero we located by secant iteration.

At the turn, a quadratic approximation has two nearby roots when $f f''<0$ and none when $f f''>0$. On the side with a resolved maximum we recovered a second stationary point with one positive transverse curvature after releasing the extra constraint. At the adjacent integer the local profile gave the opposite sign of $f f''$. This is evidence for a local maximum and saddle meeting at a fold. Matrix dimension is discrete, so the test brackets the endpoint between two integers.

\begin{table}[!htbp]
\centering
\caption{Endpoints of the tracked branches in field 11. Each pair lists the adjacent matrix sizes used to check the local profile. The first four rows give the first resolved maximum when moving toward larger $N$. The final row gives the last resolved maximum of X.}
\label{tab:endpoints}
\small
\begin{tabular}{lrrl}
\toprule
Branch & $p=20$ & $p=32$ & Side with maximum\\
\midrule
A & $139,140$ & $138,139$ & higher $N$\\
C & $177,178$ & $177,178$ & higher $N$\\
B & $222,223$ & $223,224$ & higher $N$\\
D & $232,233$ & $232,233$ & higher $N$\\
X & $185,186$ & $185,186$ & lower $N$\\
\bottomrule
\end{tabular}
\end{table}

\begin{figure}[!htbp]
\centering
\includegraphics[width=\linewidth]{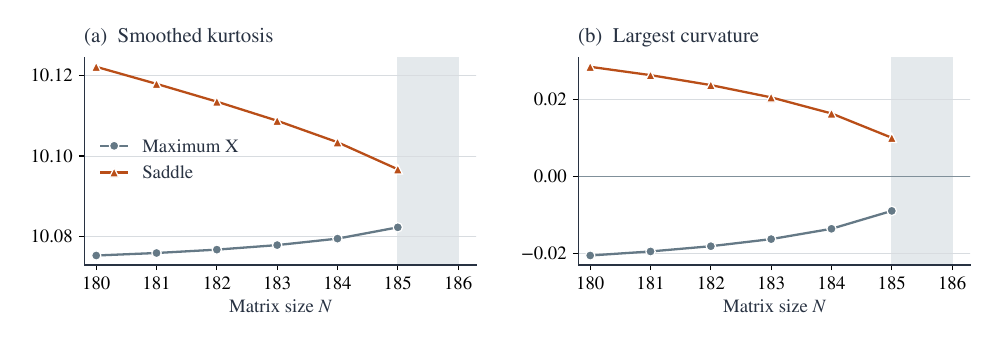}
\caption{The last resolved points of X and its companion saddle at $p=20$. The branches approach each other in kurtosis and their largest transverse curvatures approach zero from opposite sides. Table~\ref{tab:endpoints} gives the corresponding integer brackets at both cutoffs.}
\label{fig:fold}
\end{figure}

At $p=20$ we continued X forward and the nearby saddle backward at every integer from 180 through 185 (Figure~\ref{fig:fold}). At $185$ the largest transverse curvatures of X and the saddle were $-0.00898$ and $+0.01005$. The turning value of $f$ changed from $3.61\times10^{-5}$ at $185$ to $-2.52\times10^{-5}$ at $186$ in the same orientation. At $p=32$ the corresponding values were $5.78\times10^{-5}$ and $-1.24\times10^{-6}$.

\subsection{Mixing diagnostics}
\label{app:series}

The five main diagnostics use every retained move for the smoothed kurtosis and degree-two energy share, and every tenth move for the quadrupole shape and axis gaps. The expanded set adds seven statistics. They are the kurtosis at smoothing time $1/32$, the kurtosis and the maximum divided by root mean square with the sampler's coherent-state smoothing, $\log\det\Gamma$, both smoothed extrema, and the odd fraction of each smoothed state. The last three use the saved harmonics. In contrast, Figure~\ref{fig:resolution} reports the odd fraction of the aligned mean.

Across both families, 163 cases passed the kurtosis check, 156 passed all five main checks, and 140 passed all twelve. Restricting the comparison at $N=256$ to fields 7 and 16, which passed the five main checks, gives whole-flow errors of $2.00\%$ for matrix entropy and $20.32\%$ for MRS.

\subsection{Reproducibility}
\label{app:reproduce}

The sampling archive contains the plan, master seed 20261228, per-chain seeds, starting and final matrices, scalar traces, and 1,408,000 sets of harmonic coefficients. We verified the file digests, chain identities, and lengths, then reconstructed the initial field for each case. The largest discrepancy in the eigenvalues of a starting or final matrix was below $5.62\times10^{-12}$. The maximum recorded enstrophy drift was $6.35\times10^{-13}$. The degree-two energy fraction recomputed from the saved single-precision coefficients agreed with the scalar record to within $1.30\times10^{-7}$.

For ten of the 17 matrix predictions used in the spatial comparison at $N=256$ we had coefficients through degree 16 recorded to four decimal places. We checked all 33 spatial predictions, including the MRS flows and both matrix candidates for field 2, against the corresponding kurtoses. After smoothing and restriction to degrees 1 through 16, the largest absolute difference from a forecast was below $0.0038$. Table~\ref{tab:kurt} uses the original forecasts.

We checked the accelerated alignment against the original routine on ten snapshots each from vortex field 11 at $N=256$, vortex field 15 at $N=96$, and smooth field 1 at $N=128$. The largest coefficient difference was below $1.2\times10^{-12}$. The analysis archive separates the forecasts and comparisons from the later searches, block assignments, stationary solutions, curvature checks, and entropy rankings for field 11.

\end{document}